\documentclass[14pt]{amsart}
\usepackage[margin=3cm]{geometry}
\usepackage{stmaryrd}
\usepackage{microtype} 
\usepackage{amsthm,amsmath,amssymb,amsfonts}
\usepackage[alphabetic]{amsrefs}
\usepackage[skip=4pt plus1pt, indent=10pt]{parskip}
\usepackage{enumerate}
\usepackage{xcolor}
\usepackage{tikz}
\usepackage[colorlinks,bookmarks, anchorcolor=blue, citecolor=blue, linkcolor=blue,urlcolor=blue, bookmarksopenlevel=1]{hyperref}
\usepackage{tikz-cd}

\newtheorem{theorem}{Theorem}[section]
\newtheorem{proposition}[theorem]{Proposition}
\newtheorem{lemma}[theorem]{Lemma}
\newtheorem{corollary}[theorem]{Corollary}

\theoremstyle{definition}

\newtheorem{remark}[theorem]{Remark}
\newtheorem{example}[theorem]{Example}

\newcommand{\rk}{\mathop{\mathrm{rk}}\nolimits}

\newcommand{\SL}{\mathop{\mathrm{SL}}\nolimits}
\newcommand{\GL}{\mathop{\mathrm{GL}}\nolimits}

\newcommand{\Mp}{\mathop{\mathrm{Mp}}\nolimits}

\newcommand{\Orthonal}{\mathop{\mathrm{O}}\nolimits}
\newcommand{\OrthStab}{\mathop{\widetilde{\mathrm{O}}}\nolimits}

\newcommand{\Eff}{\mathop{\mathrm{Eff}}\nolimits}
\newcommand{\NL}{\mathop{\mathrm{NL}}\nolimits}
\newcommand{\NS}{\mathop{\mathrm{NS}}\nolimits}

\newcommand{\EffNL}{\Eff^{\NL}\nolimits}
\newcommand{\volHM}{\mathrm{vol}_{\mathrm{HM}}}
\newcommand{\Pic}{\mathop{\mathrm{Pic}}\nolimits}
\newcommand{\PicQ}{\mathrm{Pic}_{\mathbb{Q}}}
\newcommand{\PicR}{\mathrm{Pic}_{\mathbb{R}}}
\newcommand{\Mod}{\mathop{\mathrm{M}}\nolimits}

\newcommand{\II}{\mathop{\mathrm{II}}\nolimits}

\DeclareMathOperator{\divis}{div}
\DeclareMathOperator{\Id}{Id}

\begin{document}\baselineskip=15pt

\begin{center}
\title[The NL conjecture and effective cones of orthogonal modular varieties]{The Noether--Lefschetz conjecture and effective cones of orthogonal modular varieties}

\author{Shi He}
\address{\parbox{0.9\textwidth}{
Department of Mathematics\\[1pt]
Universiteit Antwerpen\\[1pt]
Middelheimlaan 1, 2020 Antwerpen, Belgium
\vspace{1mm}}}
\email{{shi.he@uantwerpen.be}}

\thanks{The author was supported by the grant scheme DOCPRO4 of the Bijzonder Onderzoeksfonds (BOF) of the University of Antwerp. The author also received support from the Deutsche Forschungsgemeinschaft (DFG) -- Project-ID 491392403 -- TRR 358.  
}

\maketitle

\end{center}

\begin{abstract}
For the moduli space $\mathcal{F}_{2d}$ of quasi-polarized K3 surfaces of degree $2d$, we prove that the Noether--Lefschetz (NL) cone is strictly contained in the effective cone for all $d\geq 183$ and many smaller values of $d$. More generally, for the orthogonal modular variety $\mathcal{F}_\Lambda=\mathcal{D}_\Lambda/\Gamma$ associated with an even lattice $\Lambda$ of signature $(2,n)$ with $n\geq 3$ that splits off two hyperbolic planes, these two cones differ whenever $n$ or the discriminant of $\Lambda$ is sufficiently large. Moreover, for the even unimodular lattice $\mathrm{II}_{2,8r+2}$ of signature $(2,8r+2)$, we prove that they coincide if and only if $r\leq 3$.
\end{abstract}

\setcounter{tocdepth}{1} 
%\tableofcontents

\section{Introduction}
The cone of effective divisors $\Eff(X)$ of a variety $X$ is a basic invariant that encodes essential information about the birational models of $X$. For example, it often admits a decomposition into chambers corresponding to birational models of $X$, and extremal rays of its closure, the pseudo-effective cone $\overline{\Eff}(X)$, are often spanned by exceptional divisors of birational contractions of $X$.

The study of effective cones of moduli spaces has a long history, going back to Harris--Mumford~\cite{HM82} and Mumford~\cite{Mum83}, who located the canonical class in the effective cone to prove that $\mathcal M_g$ and $\mathcal A_g$ are of general type for large $g$, see~\cites{Har84,EH87,HM90,FP05,Far06,Far09,FJP25} and the references therein. Despite much work, explicit descriptions of the entire effective cone remain rare. Among the known examples are $\overline{\mathcal M}_3$ and $\overline{\mathcal M}_{2,1}$, see~\cite{Rul01}, and the perfect cone compactifications of $\mathcal A_g$ for $2\leq g\leq5$, see~\cites{Wei85,SM92,FGSMV14} (see also~\cite{GIMS24}*{Section~5} for an overview). In general, the effective cone need not be finitely generated, as is the case for $\overline{\mathcal M}_{1,n}$ with $n\geq3$, see~\cite{CC14}, and for $\overline{\mathcal M}_{g,n}$ with $g,n\geq2$, see~\cites{Mul17,Mul21}.

In contrast to the moduli spaces above, where effective divisors usually require delicate constructions, the moduli space $\mathcal F_{2d}$ of quasi-polarized K3 surfaces of degree $2d$ comes with a countable collection of natural geometric divisors, the \emph{Noether--Lefschetz (NL) divisors}, whose union parametrizes the K3 surfaces of Picard number at least two. The \emph{Noether--Lefschetz conjecture} of Maulik--Pandharipande~\cite{MP13}*{Conjecture~3} predicts that NL divisors span $\PicQ(\mathcal F_{2d})$. It is now a theorem, proved by Greer--Li--Tian~\cite{GLT15} for small degrees and by Bergeron--Li--Millson--Moeglin~\cite{BLMM17} in full generality. Its natural effective analogue, the main object of this paper, asks whether NL divisors also generate the effective cone. Peterson initiated the study of the \emph{NL cone} $\EffNL(\mathcal F_{2d})$, the cone generated by the classes of NL divisors, and asked the following questions in his thesis~\cite{Pet15}*{Questions~4.5.2 and~4.5.3}:
\begin{enumerate}
    \item Is $\EffNL(\mathcal F_{2d})$ finitely generated?
    \item Can we compute its generators?
    \item Is $\EffNL(\mathcal F_{2d})$ equal to the pseudo-effective cone $\overline{\Eff}(\mathcal F_{2d})$?
\end{enumerate}
Bruinier--M\"oller~\cite{BM19}*{Theorem~1.1} answered the first question positively by proving that $\EffNL(\mathcal F_{2d})$ is rational polyhedral for all $d$. For each $d$, Barros--Beri--Flapan--Williams~\cite{BBFW25} described an explicit finite generating set of the NL cone and determined the minimal generators for $1\leq d\leq20$. Moreover, Barros--Flapan--Zuffetti~\cite{BFZ25} gave a numerical criterion for an NL divisor to span an extremal ray of the pseudo-effective cone. In particular, they proved that the unigonal divisor spans such a ray for every $d$, which partially answers the third question. 

In this paper, we focus on the third question. By the results above, a positive answer to it would give a complete description of the effective cone of $\mathcal F_{2d}$. In particular, it would be rational polyhedral, in contrast to that of $\overline{\mathcal M}_{g,n}$. However, our first result shows that the answer is negative for all but finitely many $d$, which suggests that new tools are needed to study $\Eff(\mathcal F_{2d})$.

\begin{theorem}\label{thm:K3-Intro}
	Let $\mathcal{F}_{2d}$ be the coarse moduli space of quasi-polarized K3 surfaces of degree $2d$. If $d\geq183$ or $d=ar^2$ for positive integers $a,r$ with $3\leq a\leq22$ and $a\neq4$, then $\EffNL(\mathcal{F}_{2d})$ is strictly contained in $\Eff(\mathcal{F}_{2d})$.
\end{theorem}

For the values $d\geq3$ with $d\neq4$ that are not covered by Theorem~\ref{thm:K3-Intro}, our method may still apply, but the required computation becomes too complex (see Appendix~\ref{app:K3-code}). For $d=1,2,4$, our method cannot decide whether the two cones coincide, see Example~\ref{ex:K3-low-degree-fail}. It would be interesting to settle these remaining cases.
 
We attack this problem by viewing $\mathcal F_{2d}$ as an orthogonal modular variety, as in~\cites{BM19,BBFW25}. By the global Torelli theorem and the surjectivity of the period map, $\mathcal F_{2d}\cong\mathcal D_{\Lambda_{2d}}/\OrthStab^+(\Lambda_{2d})$, where $\Lambda_{2d}=\mathrm U^{\oplus2}\oplus\mathrm E_8(-1)^{\oplus2}\oplus\langle-2d\rangle$, $\mathcal D_{\Lambda_{2d}}$ is a Hermitian symmetric domain of type IV, and $\OrthStab^+(\Lambda_{2d})$ is the discriminant kernel, see Section~\ref{sec:Heegner}. Under this isomorphism, NL divisors are the irreducible components of Heegner divisors, which in this case are also the supports of primitive Heegner divisors (see Section~\ref{sec:HeegnerNL} for the precise relation). More generally, every even lattice $\Lambda$ of signature $(2,n)$ defines an orthogonal modular variety $\mathcal F_\Lambda=\mathcal D_\Lambda/\OrthStab^+(\Lambda)$ together with a family of Heegner divisors. Following~\cite{BBFW25}, we call the cone $\EffNL(\mathcal F_\Lambda)$ generated by their irreducible components the \emph{NL cone} of $\mathcal F_\Lambda$. Up to finite covers, such orthogonal modular varieties include partial compactifications of moduli spaces of varieties, such as those of cubic fourfolds~\cites{Voi86,Has00,Laz10,Loo09}, lattice-polarized K3 surfaces~\cite{Dol96}, and polarized hyperk\"ahler manifolds~\cite{GHS2011}.

Peterson's questions extend naturally to $\mathcal F_\Lambda$. When $\Lambda$ splits off two copies of the hyperbolic plane $\mathrm U$, the first question was answered in~\cite{BM19} for $n\geq3$ and the second in~\cite{BBFW25} for $n\geq4$. Much less is known about the third question: beyond the trivial cases of Picard rank one, Barros--Flapan--Zuffetti~\cite{BFZ25} proved that the two cones coincide for $\Lambda=\mathrm U^{\oplus2}\oplus\langle-2\rangle\oplus\langle-6\rangle$, where $\mathcal F_\Lambda$ partially compactifies a moduli space of hyperk\"ahler fourfolds of Kummer type. Our remaining results show that such coincidences are rare. We assume throughout that $\Lambda$ splits off $\mathrm U^{\oplus2}$ and $n\geq3$. Then $\PicQ(\mathcal F_\Lambda)$ is spanned by Heegner divisors~\cite{BLMM17} and has a description in terms of modular forms, see Section~\ref{sec:Vmodular}. We first settle the question for even unimodular lattices.

\begin{theorem}\label{thm:UniMod-Intro}
Let $\II_{2,8r+2} := \mathrm{U}^{\oplus 2} \oplus \mathrm{E}_8(-1)^{\oplus r}$ be the unique even unimodular lattice of signature $(2, 8r+2)$. Then $\EffNL(\mathcal{F}_{\II_{2,8r+2}})$ is strictly contained in $\Eff(\mathcal{F}_{\II_{2,8r+2}})$ if and only if $r\geq 4$.
\end{theorem}

For arbitrary $\Lambda$, the two cones differ as soon as the discriminant or the rank of $\Lambda$ is large.

\begin{theorem}\label{thm:Large-Dim-Dis-Intro}
    Let $\Lambda = \mathrm{U}^{\oplus 2} \oplus \Lambda_0$ be an even lattice of signature $(2,n)$ with $n\geq 3$. 
    \begin{enumerate}
    	\item If $|A_{\Lambda}|\geq 180^{(2n+1)(n+1)}$, then $\EffNL(\mathcal{F}_{\Lambda})$ is strictly contained in $\Eff(\mathcal{F}_{\Lambda})$.
    	\item  If $n\geq192$, then $\EffNL(\mathcal{F}_{\Lambda})$ is strictly contained in $\Eff(\mathcal{F}_{\Lambda})$.
    \end{enumerate}
\end{theorem}

Part~(1) applies, for instance, to the orthogonal modular varieties associated with lattice-polarized K3 surfaces and polarized hyperk\"ahler manifolds whenever the lattice splits off $\mathrm U^{\oplus2}$ and has large discriminant. The bounds in Theorem~\ref{thm:Large-Dim-Dis-Intro} are far from optimal. Since sharper bounds would not yield direct new geometric applications, we keep these coarse bounds to simplify the arguments.

Since there are only finitely many isomorphism classes of definite even lattices of a given rank and bounded discriminant~\cite{Sie57}*{Theorem~12}, Theorem~\ref{thm:Large-Dim-Dis-Intro} implies the following finiteness result, in the spirit of a result of Ma~\cite{Ma17}*{Theorem~1.1}.

\begin{corollary}\label{cor:Finiteness}
Up to isomorphism, there are only finitely many even lattices $\Lambda = \mathrm{U}^{\oplus 2} \oplus \Lambda_0$ of signature $(2,n)$ with $n\geq3$ such that 
\[
\EffNL(\mathcal{F}_{\Lambda}) = \Eff(\mathcal{F}_{\Lambda}).
\]
\end{corollary}

\subsection{Strategy of the proof}
To prove strict containment, we exhibit an effective divisor class $A=\lambda-\sum_ib_iR_i$ on $\mathcal F_\Lambda$ outside the NL cone, where $\lambda$ is the Hodge class, the $R_i$ are distinct NL divisors, and $b_i>0$.

To prove that $A$ is effective, we interpret $H^0(\mathcal F_\Lambda,kA)$ as the space of orthogonal modular forms of weight $k$ with prescribed vanishing orders along the $R_i$, each of which is itself the image of an orthogonal modular variety of dimension $n-1$. Following Ma~\cite{Ma17}, we apply Hirzebruch--Mumford proportionality to $\mathcal F_\Lambda$ and to the $R_i$ to estimate the growth of $h^0(\mathcal F_\Lambda,kA)$ as $k\to\infty$. This gives a sufficient, but not necessary, criterion for such classes to be big and hence effective (Proposition~\ref{prop:bigness}).

To show that $A$ lies outside the NL cone, we construct a linear
functional $\varphi$ on $\PicR(\mathcal F_\Lambda)$ that is
nonnegative on the NL cone but negative on $A$. By the results of~\cites{Bor99,McG03,Bru02,Bru14,BLMM17}, see also~\cite{BZ24}*{Remark~4.9}, we can interpret $\PicQ(\mathcal{F}_\Lambda)$ as the dual space of $\mathrm{Mod}^\circ_{1+\frac{n}{2},\rho^*_\Lambda}(\mathbb Q)$, the space of vector-valued almost cusp forms with rational Fourier coefficients (see Section~\ref{sec:Vmodular}). Under this interpretation and double duality, every functional $\varphi$ corresponds to a modular form $\mathfrak{L}_\varphi$ in $\mathrm{Mod}^\circ_{1+\frac{n}{2},\rho^*_\Lambda}$. The conditions on $\varphi$ then translate into conditions on the primitive Fourier coefficients of $\mathfrak{L}_\varphi$.

The choice of $\varphi$ is the most technical part of the paper. We start from the normalized Hodge degree $\deg_\lambda\colon\PicQ(\mathcal F_\Lambda)\to\mathbb{Q}$, which corresponds to the negative of the Eisenstein series $E_\Lambda\in\mathrm{Mod}^\circ_{1+\frac{n}{2},\rho^*_\Lambda}(\mathbb Q)$, see~\cites{BK02,Kud03}. It is positive on all NL divisors, and indeed on all nonzero effective divisors on $\mathcal{F}_\Lambda$. Hence $\deg_\lambda$ alone cannot separate the NL and effective cones. We therefore perturb $-E_\Lambda$ by another modular form $G$ so that the functional corresponding to $\mathfrak{L}:=-E_\Lambda+G$ separates the two cones. For fixed $A$, this amounts to comparing the primitive Fourier coefficients of $E_\Lambda$ and $G$. We summarize sufficient conditions in Proposition~\ref{prop:separation}. In each case considered in this paper, we choose $A$ and $G$ accordingly.

The above strategy applies directly if $|A_\Lambda|$ is sufficiently large or $A_\Lambda$ has few generators. To obtain more general results, we use the fact that effective classes outside the NL cone pull back to such classes along the finite maps $\mathcal F_\Lambda\to\mathcal F_{\Lambda'}$ induced by finite-index lattice embeddings $\Lambda\subset\Lambda'$ (Lemma~\ref{lem:sec-change-lattice}). This allows us to deduce the case $d=ar^2$ in Theorem~\ref{thm:K3-Intro} from the case $d=a$, and to reduce Theorem~\ref{thm:Large-Dim-Dis-Intro}~(2) to lattices whose discriminant group has at most three generators.

\subsection{Further questions}
We conclude with some related questions: (1) Our effective classes outside the NL cone are obtained from dimension estimates for spaces of modular forms. It would be interesting to construct them geometrically. (2) By Corollary~\ref{cor:Finiteness}, the two cones coincide for only finitely many lattices. It is natural to ask which lattices these are and what the coincidence means geometrically. (3) Finally, little is known about the effective cone itself: is it rational polyhedral, for instance for $\mathcal F_{2d}$ or for moduli spaces of polarized hyperk\"ahler manifolds?

\subsection{Structure of the paper}
In Section~\ref{sec2}, we recall orthogonal modular varieties, their Heegner and NL divisors and their rational Picard groups, and we prove a bigness criterion. In Section~\ref{sec:separation}, we formulate the separation conditions and collect the estimates for Fourier coefficients used later. Sections~\ref{sec:K3}, \ref{sec:unimodularcase} and~\ref{sec:generalcase} prove Theorems~\ref{thm:K3-Intro}, \ref{thm:UniMod-Intro} and~\ref{thm:Large-Dim-Dis-Intro}, respectively. Appendix~\ref{app:K3-code} contains the SageMath code used in Section~\ref{sec:K3}.

\subsection*{Acknowledgments}The author is deeply grateful to his supervisor, Ignacio Barros, for introducing him to this problem, for carefully explaining~\cite{BBFW25} and the program in Appendix~\ref{app:K3-code}, for many valuable comments on earlier drafts of this paper, and for many discussions and constant encouragement. He is also grateful to his co-advisor, Charles Vial, for his support during the author's visit to Bielefeld, where discussions led to some of the initial ideas of this paper. The author would like to thank Zhiyuan Li for suggesting the large discriminant case in 2025, for inviting him to the SCMS, and for helpful discussions during the visit that benefited this paper. Finally, the author thanks Paul Kiefer for helpful discussions during the preparation of this paper.

\subsection*{AI disclosure}
Since the joint preprint~\cite{BHK26}, the author has been working on generalizing the notion of slope introduced there and using it to show that the NL cone and the effective cone differ. In September 2026, the author asked ChatGPT-Astra to find an effectivity criterion for divisor classes of the form $\lambda-bP_{1,0}$ and to decide whether such a class lies in the NL cone of $\mathcal F_{\mathrm{II}_{2,34}}$. ChatGPT-Astra solved this problem using Ma's paper~\cite{Ma17}, which brought his work to the author's attention. It soon became clear that the same approach extends to arbitrary orthogonal modular varieties, and this observation was the starting point of the present paper. Subsequently, ChatGPT-Astra 6 and 6.1 were used to estimate Fourier coefficients of modular forms and to test candidate perturbations. The author then verified and adjusted these computations to obtain the divisor classes in this paper. The paper was written by the author, with Claude Opus 5.5 used for proofreading and language polishing in the final stage. The author takes full responsibility for the
content and correctness of the paper.

\section{Preliminaries}
\label{sec2}
In this section, we first fix the notation for orthogonal modular varieties and the conventions for Heegner divisors on the coarse quotients. We then describe the rational Picard group in terms of vector-valued modular forms and introduce the NL and effective cones. Finally, we recall Hirzebruch--Mumford proportionality, prove an effectivity criterion based on it, and relate the volumes involved to Fourier coefficients of Eisenstein series. Throughout this section, unless otherwise stated, $\Lambda$ is an even lattice of signature $(2,n)$ with $n\geq3$ that splits off $\mathrm U^{\oplus2}$.

\subsection{Orthogonal modular varieties}
\label{sec:Heegner}
In this paper, an \emph{even lattice} is a finite free $\mathbb Z$-module $\Lambda$ with a nondegenerate symmetric bilinear form $(\cdot,\cdot)\colon\Lambda\times\Lambda\to\mathbb Z$ such that $(x,x)\in2\mathbb Z$ for all $x\in\Lambda$. We write
\[
\mathrm q_\Lambda(x)=\frac{(x,x)}{2},\qquad \Lambda_{\mathbb Q}=\Lambda\otimes_{\mathbb Z}\mathbb Q, \qquad\Lambda_{\mathbb C}=\Lambda\otimes_{\mathbb Z}\mathbb C,
\]
and use the same notation for the extended forms. The dual lattice and the discriminant group are
\[
\Lambda^\vee=\{x\in\Lambda_{\mathbb Q}:(x,\Lambda)\subseteq\mathbb Z\},\qquad A_\Lambda=\Lambda^\vee/\Lambda,
\]
and $A_\Lambda$ carries the discriminant form and its bilinear pairing
\[
\bar{\mathrm q}_\Lambda(x+\Lambda)=\mathrm q_\Lambda(x)\bmod\mathbb Z,\qquad\bar b_\Lambda(x+\Lambda,y+\Lambda)=(x,y)\bmod\mathbb Z.
\]
Throughout the paper, we write $D=|A_\Lambda|$ for the order of the discriminant group. The \emph{level} of $\Lambda$ is the smallest integer $N\geq1$ with $N\mathrm q_\Lambda(\Lambda^\vee)\subseteq\mathbb Z$. A nonzero $x\in \Lambda$ is called \emph{primitive} if $\Lambda/\mathbb Zx$ is torsion free. For a primitive $x\in\Lambda$, let $\divis(x)$ denote the positive generator of the ideal $(x,\Lambda)\subseteq\mathbb Z$, called the \emph{divisibility} of $x$. We write $\mathrm U$ for the hyperbolic plane, $\mathrm E_8$ for the positive definite $\mathrm E_8$-lattice, $L(a)$ for $L$ with its form multiplied by $a$, and $\langle a\rangle$ for $\mathbb Zx$ with $(x,x)=a$.

Let $\Lambda$ have signature $(2,n)$. The analytic domain $\{[Z]\in\mathbb P(\Lambda_{\mathbb C}):(Z,Z)=0,\ (Z,\overline Z)>0\}$ has two connected components, each a Hermitian symmetric domain of type IV and dimension $n$. We fix one and denote it by $\mathcal D_\Lambda$. Let $\Orthonal^+(\Lambda)\subset\Orthonal(\Lambda)$ be the stabilizer of $\mathcal D_\Lambda$, and let
\[
\OrthStab^+(\Lambda):=\ker\bigl(\Orthonal^+(\Lambda)\longrightarrow\Orthonal(A_\Lambda)\bigr)
\]
be the \emph{discriminant kernel}. For a finite-index subgroup $\Gamma\subset\Orthonal^+(\Lambda)$, the \emph{orthogonal modular variety} $\mathcal F_\Lambda(\Gamma):=\mathcal D_\Lambda/\Gamma$ is a normal quasi-projective variety with finite quotient singularities, hence $\mathbb Q$-factorial.  Its Baily--Borel compactification $\overline{\mathcal F_\Lambda(\Gamma)}^{\mathrm{BB}}$ is normal and projective, and its boundary is a finite union of points and modular curves~\cite{BB66}. We denote the quotient map by $\pi\colon\mathcal D_\Lambda\to\mathcal F_\Lambda(\Gamma)$. The line bundle $\mathcal O_{\mathcal D_\Lambda}(-1)$ on $\mathcal D_\Lambda$ descends to a $\mathbb Q$-line bundle $\mathcal L$ on $\mathcal F_\Lambda(\Gamma)$, called the \emph{automorphic line bundle} of weight $1$, whose class $\lambda$, the \emph{Hodge class}, extends to an ample class on $\overline{\mathcal F_\Lambda(\Gamma)}^{\mathrm{BB}}$. Throughout the paper, we work with coarse quotients and rational Picard groups $\PicQ(X)=\Pic(X)\otimes\mathbb Q$, and we use the same notation for a divisor and its class.

\begin{example}\label{ex:moduliK3}
A \emph{quasi-polarized K3 surface of degree $2d$} is a pair $(S,H)$ consisting of a complex K3 surface $S$ and a primitive big and nef class $H\in\Pic(S)$ with $H^2=2d$. An isomorphism $(S,H)\to(S',H')$ is an isomorphism $g\colon S\to S'$ with $g^*H'=H$. By the global Torelli theorem, two such pairs $(S,H)$ and $(S',H')$ are isomorphic if and only if there is an integral Hodge isometry $H^2(S,\mathbb Z)\xrightarrow{\sim}H^2(S',\mathbb Z)$ carrying $H$ to $H'$. Equipped with the cup product, $H^2(S,\mathbb Z)$ is isometric to the K3 lattice $\Lambda_{\mathrm{K3}}:=\mathrm U^{\oplus3}\oplus\mathrm E_8(-1)^{\oplus2}$. Let $e,f$ be a standard basis of the first copy of $\mathrm U$, and set $h=e+df$. Then $(h,h)=2d$ and 
\[
\Lambda_{2d}:=(h)^\perp=\mathrm U^{\oplus2}\oplus\mathrm E_8(-1)^{\oplus2}\oplus\mathbb Z\ell, \quad\hbox{ where } \ell = df - e, \quad (\ell,\ell) = -2d.
\]
The discriminant group $A_{\Lambda_{2d}}\cong\mathbb Z/2d\mathbb Z$ is generated by $\ell_*:=\frac{\ell}{2d}+\Lambda_{2d}$.
Given $(S,H)$, choose a marking $\phi\colon H^2(S,\mathbb Z)\xrightarrow{\sim}\Lambda_{\mathrm{K3}}$ with $\phi(H)=h$ and $\phi(H^{2,0}(S))\in\mathcal D_{\Lambda_{2d}}$. The $\OrthStab^+(\Lambda_{2d})$-orbit of the resulting period point is independent of the marking. By the Torelli theorem and the surjectivity of the period map, the assignment
\[
(S,H)\longmapsto [\phi(H^{2,0}(S))]\in \mathcal F_{\Lambda_{2d}}
=\mathcal D_{\Lambda_{2d}}/\OrthStab^+(\Lambda_{2d})
\]
identifies the isomorphism classes of such pairs with the points of this orthogonal quotient, and hence the coarse moduli space $\mathcal F_{2d}$ of quasi-polarized K3 surfaces of degree $2d$ with $\mathcal{F}_{\Lambda_{2d}}$, see~\cite{Huy16}*{Sections~6.3 and~6.4}.
\end{example}

\subsection{Heegner and NL divisors}
\label{sec:HeegnerNL}
In this subsection, we assume that $\Gamma \subset \OrthStab^+(\Lambda)$. For $x\in\Lambda^\vee$ with $\mathrm q_\Lambda(x) < 0$, let $K_x = x^\perp\cap\Lambda$, a primitive sublattice of signature $(2,n-1)$.  For $m\in \mathbb{Q}$ and $\mu \in A_\Lambda$, we set
\[
\Omega_{m,\mu}:= \{x\in \Lambda^\vee: \mathrm q_\Lambda(x) = -m,\ x \in \mu + \Lambda \}\;\;\; \hbox{and} \;\;\; \mathcal D_x := \{[Z]\in\mathcal D_\Lambda: (Z,x)=0\},
\]
and we write $\Omega^{\mathrm{prim}}_{m,\mu}\subseteq\Omega_{m,\mu}$ for the subset of vectors that are primitive in $\Lambda^\vee$. Each $\mathcal D_x$ is a hyperplane section of $\mathcal D_\Lambda$ and is the type IV domain attached to $K_x$. A pair $(m,\mu)\in\mathbb Q_{\geq0}\times A_\Lambda$ is called \emph{admissible} if $\Omega_{m,\mu} \neq \emptyset$, and \emph{positive} if in addition $m>0$. If $\Gamma$ is neat and $\Gamma_x \subset \Gamma$ is the stabilizer of $x$, then the natural map
\[
\mathcal{D}_x/\Gamma_x \to \mathcal{F}_\Lambda(\Gamma)
\]
is a finite unramified morphism and defines a divisor $\mathrm{Z}_\Gamma(x)$ on $\mathcal{F}_\Lambda(\Gamma)$ by pushforward. If $\Gamma$ is not neat, choose
a neat normal subgroup $\Gamma'\subset \Gamma$ of finite index, with quotient map $p\colon \mathcal F_\Lambda(\Gamma') \to \mathcal{F}_\Lambda(\Gamma)$, and define
\[
\mathrm Z_\Gamma(x)=\frac{1}{\deg p}\,p_*\Bigl(\sum_{\gamma\in\Gamma'\backslash\Gamma/\Gamma_x}\mathrm Z_{\Gamma'}(\gamma x)\Bigr).
\]
Here $\deg p$ is the degree of the map of coarse varieties.  This definition is independent of $\Gamma'$, see~\cite{Kud04}*{(2.12)}, and also~\cite{LY26}*{Section~2.3}. For every positive admissible pair $(m,\mu)$, we define
\[
H_{m,\mu} = \sum_{x\in\Gamma\backslash \Omega_{m,\mu}} \mathrm{Z}_\Gamma(x)\;\;\; \hbox{and}\;\;\; P_{m,\mu} = \sum_{x\in\Gamma\backslash \Omega^{\mathrm{prim}}_{m,\mu}} \mathrm{Z}_\Gamma(x).
\]
We call $H_{m,\mu}$ the \emph{Heegner divisor} and $P_{m,\mu}$ the \emph{primitive Heegner divisor} of index $(m,\mu)$. Heegner divisors are compatible with pullback to deeper levels: we have $p^*H_{m,\mu} = H_{m,\mu}$ for every finite-index subgroup $\Gamma' \subset \Gamma$, where $p\colon\mathcal F_\Lambda(\Gamma')\to\mathcal F_\Lambda(\Gamma)$ is the induced finite map. Here, we define Heegner divisors only for positive admissible pairs, since $\mathcal D_x=\emptyset$ whenever $x\neq0$ and $\mathrm q_\Lambda(x)\geq0$. Finally, we set $H_{0,0}:=-\lambda$. We emphasize that this is a divisor class, not a divisor. 

By construction, $H_{m,\mu}$ and $P_{m,\mu}$ are the $\mathbb Q$-divisors on $\mathcal{F}_\Lambda(\Gamma)$ characterized by
\begin{equation}\label{eq:analytic-Heegner}
	\pi^*H_{m,\mu}=\sum_{x\in \Omega_{m,\mu}}\mathcal D_x,\qquad\pi^*P_{m,\mu}=\sum_{x\in \Omega^{\mathrm{prim}}_{m,\mu}}\mathcal D_x.
\end{equation}
Since $\mathcal D_{x}=\mathcal D_{-x}$, we have $H_{m,\mu}=H_{m,-\mu}$ and $P_{m,\mu}=P_{m,-\mu}$, and each hyperplane in \eqref{eq:analytic-Heegner} occurs with multiplicity
\[
\eta_\mu=\begin{cases}2,&2\mu=0,\\1,&2\mu\neq0.\end{cases}
\]
By~\cite{BM19}*{Lemma~4.2}, Heegner and primitive Heegner divisors are related by
\begin{equation}\label{eq:HPDivRelation}
	H_{m,\mu}=\sum_{t\geq1}\ \sum_{\substack{\delta\in A_\Lambda\\t\delta=\mu}}P_{m/t^2,\delta},\qquad
	P_{m,\mu}=\sum_{t\geq1}\mu(t)\sum_{\substack{\delta\in A_\Lambda\\t\delta=\mu}}H_{m/t^2,\delta},
\end{equation}
where $\mu(\cdot)$ is the M\"obius function. In particular, Heegner and primitive Heegner divisors span the same subspace of $\PicQ(\mathcal F_\Lambda(\Gamma))$.

For general $\Gamma$, neither $H_{m,\mu}$ nor $P_{m,\mu}$
need be irreducible or reduced. See~\cite{BBFW25}*{Section~2.1} for a more detailed discussion. We call an irreducible component of a Heegner divisor, with its reduced structure, a \emph{Noether--Lefschetz (NL) divisor}. It is the reduced image $\pi(\mathcal D_x)$ for some $x\in\Lambda^\vee$ with $\mathrm q_\Lambda(x)<0$. When $\Lambda$ splits off $\mathrm U^{\oplus 2}$ and $\Gamma=\OrthStab^+(\Lambda)$, Eichler's criterion implies that $\Omega^{\mathrm{prim}}_{m,\mu}$ consists of a single nonempty $\Gamma$-orbit for every positive admissible pair $(m,\mu)$, see~\cite{BM19}*{Lemma~4.3}. Hence the support of $P_{m,\mu}$ is a prime divisor, which we denote by $R_{m,\mu}$. It is the reduced image $\pi(\mathcal D_x)$ for any $x\in\Omega^{\mathrm{prim}}_{m,\mu}$. In this case, the NL divisors are exactly the $R_{m,\mu}$ and hence generate the same cone as the primitive Heegner divisors. This fails in general if $\Lambda$ does not split off $\mathrm U^{\oplus2}$ or $\Gamma\neq\OrthStab^+(\Lambda)$.

\begin{remark}\label{rem:NL-Heegner}
The name NL divisor comes from geometry, see~\cite{Deb20}*{Section~2.1}. Heegner and primitive Heegner divisors, on the other hand, carry natural multiplicities arising from their arithmetic definition. Although some of these notions coincide in our setting, they differ in general, so we distinguish between Heegner, primitive Heegner and NL divisors. For a summary, see~\cite{LY26}*{Sections~2.3 and~3.2}.
\end{remark}

From now on, unless explicitly stated otherwise, we take $\Gamma=\OrthStab^+(\Lambda)$. Whenever an NL divisor $R_{m,\mu}$ appears, we implicitly associate it with a vector $x\in \Omega^{\mathrm{prim}}_{m,\mu}$, and we set
\begin{equation}\label{eq:induced-divisor-group}
	\Gamma_{K_x}:= \operatorname{im}\bigl(\operatorname{Stab}_{\Gamma}(\mathcal{D}_x)\longrightarrow\Orthonal^+(K_x)\bigr).
\end{equation}
Every element of $\OrthStab^+(K_x)$ extends by the identity on $\mathbb Qx$ to an element of $\Gamma$, so $\Gamma_{K_x}$ has finite index in $\Orthonal^+(K_x)$. The quotient $\mathcal D_x/\Gamma_{K_x}$ is the normalization of $R_{m,\mu}=\pi(\mathcal D_x)$. Let $\varepsilon_{m,\mu}$ be the ramification index of the quotient map $\pi$ along $\mathcal D_x$. Comparing multiplicities in \eqref{eq:analytic-Heegner}, we obtain
\begin{equation}\label{eq:prim-red-relation}
	P_{m,\mu}=\frac{\eta_\mu}{\varepsilon_{m,\mu}}R_{m,\mu}.
\end{equation}
By~\cite{GHS07KodK3}*{Corollary~2.13}, we have $\varepsilon_{m,\mu}=2$ if $\sigma_x\in\Gamma$ or $-\sigma_x\in\Gamma$, and $\varepsilon_{m,\mu}=1$ otherwise, where $\sigma_x(y)=y-\frac{2(x,y)}{(x,x)}x$ is the reflection in $x$.

\begin{remark}\label{rem:Heegner-conventions}
	In much of the literature, for example in~\cites{Bor99,Bru02,BM19,BBFW25}, Heegner divisors are essentially divisors on the quotient stack $[\mathcal D_\Lambda/\mathrm{P}\Gamma]$, where $\mathrm P\Gamma=\Gamma/(\Gamma\cap\{\pm1\})$. Consequently, their multiplicities along the reduced supports differ from ours: in the stack convention $P_{m,\mu}=\eta_\mu R_{m,\mu}$, compare~\cite{BM19}*{Lemma~4.3}, whereas on the coarse quotient we have \eqref{eq:prim-red-relation}.
\end{remark}

\begin{example}\label{ex:K3-NL}
	On $\mathcal F_{2d}$, the irreducible components of the classical NL loci, whose union is the locus of K3 surfaces of Picard number at least two, are exactly the supports $R_{m,\mu}$ of primitive Heegner divisors. This justifies the name. More precisely, following~\cite{MP13}*{Section~0.2}, for integers $h,a$, set $m:=a^2/(4d)-(h-1)$ and let $D_{h,a}$ be the divisor parametrizing quasi-polarized K3 surfaces $(S,H)$ admitting a class $\beta\in\Pic(S)$ with $\beta^2=2h-2$ and $\beta\cdot H=a$, each such class counted with multiplicity one. Under a marking $\phi$ as in Example~\ref{ex:moduliK3}, the orthogonal projection $x$ of $\phi(\beta)$ satisfies
	\[
	x=\phi(\beta)-\frac{a}{2d}(e+df)\in\Omega_{m,a\ell_*}.
	\]
	Note that $m>0$ by the Hodge index theorem. This gives $D_{h,a}=H_{m,a\ell_*}$ by \eqref{eq:analytic-Heegner}, see~\cite{MP13}*{Lemma~3} and~\cite{BM19}*{(14)}. Since the projection identifies $\Lambda_{\mathrm{K3}}/\mathbb Z(e+df)$ with $\Lambda_{2d}^\vee$, the vector $x$ is primitive in $\Lambda_{2d}^\vee$ if and only if $\mathbb ZH+\mathbb Z\beta$ is saturated in $\Pic(S)$. Hence the support $R_{m,a\ell_*}$ of the primitive Heegner divisor $P_{m,a\ell_*}$ parametrizes those $(S,H)$ for which $H$ and a class $\beta$ as above generate a primitive rank-two sublattice of $\Pic(S)$. In particular, $D_{1,1}=H_{1/(4d),\ell_*}=P_{1/(4d),\ell_*}$ is supported on the unigonal divisor $U_d$ of Section~\ref{sec:K3}.
\end{example}

\subsection{Rational Picard group of orthogonal modular varieties}
\label{sec:Vmodular}
Rational Picard groups of orthogonal modular varieties have been studied extensively in the literature, from both geometric and arithmetic perspectives, see, for example,~\cites{OG86,Bor99,Bru02,MP13,GLT15,BLMM17}. The key feature of our setting is that the $\mathbb Q$-vector space $\PicQ(\mathcal{F}_\Lambda)$ is naturally dual to a space of vector-valued modular forms, as we now explain.

Let $\mathbb C[A_\Lambda]$ be the group algebra of $A_\Lambda$, with standard basis $\{\mathfrak{e}_\mu: \mu \in A_\Lambda\}$. The \emph{metaplectic group} $\Mp_2(\mathbb Z)$ is the double cover of $\SL_2(\mathbb Z)$ consisting of pairs $(\gamma, \phi)$, where $\gamma = \begin{pmatrix}
a & b\\ c&d
\end{pmatrix} \in \SL_2 (\mathbb Z)$ and $\phi$ is a holomorphic function on the upper half-plane $\mathbb{H}$ satisfying $\phi(\tau)^2=c\tau + d$. The group law is $(\gamma_1, \phi_1(\tau ))\cdot (\gamma_2, \phi_2(\tau )) = (\gamma_1\gamma_2, \phi_1(\gamma_2\tau )\phi_2(\tau ))$. Let $\rho_\Lambda: \Mp_2(\mathbb Z) \to \GL (\mathbb{C} [A_\Lambda])$ be the \emph{Weil representation} attached to $(A_\Lambda,\bar{\mathrm q}_\Lambda)$. For a concrete description in
terms of the standard generators of $\Mp_2(\mathbb{Z})$, see~\cite{Bor98}*{Section~4}. Since $\rho_\Lambda$ is unitary, its dual representation $\rho_\Lambda^*$, written in the same basis, is the complex conjugate of $\rho_\Lambda$. For $k\in\tfrac12\mathbb Z$, a \emph{modular form of weight $k$ and type $\rho_\Lambda^*$} is a holomorphic function $f:\mathbb H\to\mathbb C[A_\Lambda]$, holomorphic at $\infty$, such that
\[
f(\gamma\tau) = \phi(\tau)^{2k} \rho_\Lambda^*((\gamma,\phi))f(\tau)\quad\text{for all }(\gamma, \phi) \in \Mp_2(\mathbb Z).
\]
We denote the finite-dimensional vector space of such forms by $\mathrm{Mod}_{k,\rho^*_\Lambda}$. For other representations $\rho$ of $\Mp_2(\mathbb Z)$, such as the Weil representation of another lattice, the space $\mathrm{Mod}_{k,\rho}$ is defined in the same way. Every $f\in\mathrm{Mod}_{k,\rho^*_\Lambda}$ has a Fourier expansion
\[
f(\tau) = \sum_{(m,\mu)}a_{m,\mu}q^m\mathfrak e_\mu,\qquad q = \exp(2\pi i\tau),
\]
where $(m,\mu)$ runs over the admissible pairs. A form $f$ is called a \emph{cusp form} if $a_{0,\mu} = 0$ for all isotropic $\mu \in  A_\Lambda$, and an \emph{almost cusp form} if $a_{0,\mu}=0$ for all nonzero isotropic $\mu$. The spaces of cusp forms and of almost cusp forms are denoted  by $\mathrm{S}_{k,\rho^*_\Lambda}$ and $\mathrm{Mod}^\circ_{k,\rho^*_\Lambda} $, respectively. The space $\mathrm{Mod}_{k,\rho^*_\Lambda}$ has a basis of forms with rational Fourier coefficients~\cite{McG03}*{Theorem~5.6}. For a subspace $V\subset\mathrm{Mod}_{k,\rho^*_\Lambda}$, we write $V(\mathbb Q)$ for the forms in $V$ with rational Fourier coefficients.

For $k>2$ with $2k\equiv n-2\pmod4$, the \emph{Eisenstein series}
\begin{equation}\label{eq:Eisenstein-series-def}
E_{k,\rho^*_\Lambda}(\tau)=
\sum_{(\gamma,\phi)\in\widetilde\Gamma_\infty\backslash\Mp_2(\mathbb Z)}
\phi(\tau)^{-2k}\rho_\Lambda^*((\gamma,\phi))^{-1}\mathfrak e_0,
\end{equation}
where $\widetilde\Gamma_\infty$ is the stabilizer of $\infty$ in $\Mp_2(\mathbb Z)$, is a vector-valued modular form in $\mathrm{Mod}_{k,\rho^*_\Lambda}$ with constant term $\mathfrak e_0$. In particular, it is an almost cusp form. Its Fourier coefficients, computed in~\cite{BK01}, are all rational, and hence
\[
\mathrm{Mod}_{k,\rho^*_\Lambda}^\circ(\mathbb Q)=\mathbb Q \cdot E_{k,\rho^*_\Lambda}\oplus\mathrm S_{k,\rho^*_\Lambda}(\mathbb Q).
\]
The weight relevant to us is $k=1+\frac n2$.

Following~\cites{Pet15,BM19}, we consider the \emph{coefficient functionals}
\[
c_{m,\mu}\colon \mathrm{Mod}_{k,\rho^*_\Lambda}^\circ(\mathbb Q) \longrightarrow \mathbb{Q},\qquad f\longmapsto a_{m,\mu}.
\]
These functionals span $\bigl(\mathrm{Mod}_{k,\rho^*_\Lambda}^\circ(\mathbb Q)\bigr)^\vee$. Our key tool is the following theorem.

\begin{theorem}[\cites{Bor99,McG03,Bru02,Bru14,BLMM17,BZ24}]\label{thm:IsoPicMod}
	Let $\Lambda$ be an even lattice of signature $(2,n)$ with $n\geq3$ that splits off $\mathrm U^{\oplus2}$, and put $k=1+\frac n2$. Then the map
	\begin{equation}\label{eq:isoModPic}
		\begin{aligned}
			\Psi_\Lambda:\bigl(\mathrm{Mod}_{k,\rho^*_\Lambda}^\circ(\mathbb Q)\bigr)^\vee
			&\longrightarrow \PicQ(\mathcal F_\Lambda),\\
			c_{m,\mu}&\longmapsto[H_{m,\mu}],
		\end{aligned}
	\end{equation}
	is well defined and extends linearly to an isomorphism of $\mathbb Q$-vector spaces. Here $(m,\mu)$ ranges over the positive admissible pairs together with $(0,0)$.
\end{theorem}
Under $\Psi_\Lambda$, the preimage of the Hodge class $\lambda$ is the functional $-c_{0,0}$ (recall that $H_{0,0}=-\lambda$), which sends $E_{k,\rho^*_\Lambda}$ to $-1$ and vanishes on $\mathrm S_{k,\rho^*_\Lambda}(\mathbb Q)$.

\begin{remark}\label{rem:IsoPicMod}
	The fact that $\Psi_\Lambda$ is a well-defined $\mathbb Q$-linear map follows from~\cites{Bor99,McG03}. Injectivity follows from~\citelist{\cite{Bru02}*{Theorem~0.4} \cite{Bru14}*{Theorem~1.2}} and surjectivity from~\citelist{\cite{BLMM17}*{Theorem~1.5} \cite{BZ24}*{Corollary~4.16(1)}}.
\end{remark}
Motivated by \eqref{eq:HPDivRelation}, for a positive admissible pair $(m,\mu)$, we define the \emph{primitive coefficient functional}
\begin{equation}\label{eq:primitive-coefficient-def}
	p_{m,\mu}:=\sum_{t\geq1}\mu(t)
	\sum_{\substack{\delta\in A_\Lambda\\t\delta=\mu}}c_{m/t^2,\delta},
\end{equation}
 and we have $\Psi_\Lambda(p_{m,\mu}) = [P_{m,\mu}]$.

\subsection{Effective, Heegner and NL cones}
\label{sec2:Cones}
Let $X$ be a normal $\mathbb Q$-factorial quasi-projective variety with $\PicQ(X)$ finite-dimensional. The \emph{effective cone} $\Eff(X)\subset\PicQ(X)$ is the convex cone generated by the classes of effective divisors. If $X$ is smooth and projective with $h^1(X,\mathcal O_X)=0$, then $\PicQ(X)=\NS(X)_{\mathbb Q}$ and this is the usual effective cone. We use the same notation for the real cone in $\PicR(X)=\Pic(X)\otimes\mathbb R$ generated by effective $\mathbb R$-divisors. 

Following~\cite{BBFW25}, the \emph{Noether--Lefschetz (NL) cone} of $\mathcal{F}_\Lambda$ is
\[
	\EffNL(\mathcal{F}_\Lambda) := \mathbb Q_{\geq0} \cdot \{ \hbox{NL divisors on }\mathcal{F}_\Lambda\} = \mathbb Q_{\geq0} \cdot \{P_{m,\mu}\}.
\]
For the second equality, we used the assumption that $\Lambda$ splits off $\mathrm{U}^{\oplus2}$. Since NL divisors are effective by definition, we have $\EffNL(\mathcal F_\Lambda)\subset\Eff(\mathcal F_\Lambda)$.
By Theorem~\ref{thm:IsoPicMod} and \eqref{eq:HPDivRelation}, we have
\begin{equation}\label{eq:cones-functionals}
	\Psi_\Lambda^{-1}\bigl(\EffNL(\mathcal F_\Lambda)\bigr)=\sum_{(m,\mu)}\mathbb Q_{\geq0}\cdot p_{m,\mu}.
\end{equation}
Thus questions about the NL cone become questions about cones generated by primitive Fourier coefficient functionals.

\begin{remark}\label{rem:non-split}
	If $\Lambda$ does not split off $\mathrm U^{\oplus2}$, the map $\Psi_\Lambda$ in \eqref{eq:isoModPic} is still well defined~\cites{Bor99,McG03}. Its image is $\PicQ^{\mathrm H}(\mathcal F_\Lambda)$, the span of $\lambda$ and the Heegner divisors, which equals $\PicQ(\mathcal F_\Lambda)$ if $n\geq5$~\citelist{\cite{BLMM17} \cite{LY26}*{Theorems~1.2 and~5.1}}. If $\Psi_\Lambda$ is injective, for instance if $\Lambda$ splits off $\mathrm U\oplus\mathrm U(N)$ for some $N\geq1$~\cite{Bru14}, then $\Psi_\Lambda$ is an isomorphism onto $\PicQ^{\mathrm H}(\mathcal F_\Lambda)$. Our methods can still be used to study the subcone generated by primitive Heegner divisors and the slice $\Eff(\mathcal{F}_\Lambda) \cap \PicQ^{\mathrm H}(\mathcal F_\Lambda)$. However, when $\ker\Psi_\Lambda\neq0$, it is much more subtle to study the two cones.
\end{remark}

\begin{lemma}\label{lem:sec-change-lattice}
	Let $\Lambda\subseteq\Lambda'$ be a finite-index embedding of even lattices of signature $(2,n)$, both splitting off $\mathrm U^{\oplus2}$. Then $\OrthStab^+(\Lambda)\subset \OrthStab^+(\Lambda')$ via the embedding, which induces a finite map $f\colon\mathcal F_\Lambda\to\mathcal F_{\Lambda'}$. If $A\in\Eff(\mathcal F_{\Lambda'})\setminus\EffNL(\mathcal F_{\Lambda'})$, then $f^*A\in\Eff(\mathcal F_\Lambda)\setminus\EffNL(\mathcal F_\Lambda)$.
\end{lemma}
\begin{proof}
	Since $\Lambda\subseteq\Lambda'\subseteq\Lambda'^\vee\subseteq\Lambda^\vee$, every element of $\OrthStab^+(\Lambda)$ preserves $\Lambda'$ and acts trivially on $A_{\Lambda'}$. Hence $\OrthStab^+(\Lambda)\subseteq\OrthStab^+(\Lambda')$. Pullback preserves effectivity, and both $f^*$ and $f_*$ map NL divisors to nonnegative combinations of NL divisors. If $f^*A$ were in $\EffNL(\mathcal F_\Lambda)$, then $(\deg f)A=f_*f^*A$ would lie in $\EffNL(\mathcal F_{\Lambda'})$.
\end{proof}
The above lemma will be used to reduce our problem to ``smaller'' lattices. If $\Gamma\subset\widetilde{\mathrm{O}}^+(\Lambda)$, a similar lemma allows us to pass results on $\mathcal{F}_\Lambda$ to $\mathcal{F}_\Lambda(\Gamma)$. This is why we only study the case $\Gamma=\widetilde{\mathrm{O}}^+(\Lambda)$.

\subsection{Hirzebruch--Mumford volume and an effectivity criterion}
\label{sec:HMcriterion}
To show that certain divisor classes $\lambda - \sum_ib_i R_{m_i,\mu_i}$ are effective, we use Hirzebruch--Mumford proportionality to prove that they are big. We follow~\cite{Ma17}*{Section~4.2}, extending the branch divisor argument there to arbitrary NL divisors.

Recall that a $\mathbb Q$-Cartier divisor class $A$ on a proper variety $X$ of dimension $n$ is called big if $h^0(X,kA)\geq ck^n$ for some constant $c>0$ and all sufficiently divisible $k\gg0$. For $A = \lambda - \sum_ib_i R_{m_i,\mu_i}$, the vector space $H^0(\mathcal{F}_\Lambda, kA)$ can be interpreted as the space of orthogonal modular forms of weight $k$ with prescribed vanishing orders along each $R_{m_i,\mu_i}$. Such spaces were studied in~\cite{GHS08} via the Hirzebruch--Mumford volumes of $\mathcal{F}_\Lambda$ and of the NL divisors.

Let $\Gamma \subset \Orthonal^+(\Lambda)$ be a finite-index subgroup (not necessarily equal to $\OrthStab^{+}(\Lambda)$), and let
\[
\widetilde{\mathcal D}_\Lambda = \{Z \in \Lambda_{\mathbb C} \setminus \{0\}: [Z]\in\mathcal D_\Lambda\}
\]
be the affine cone over $\mathcal D_\Lambda$. Let $\chi: \Gamma
 \to\mathbb C^*$ be a character of finite order.
An \emph{orthogonal modular form} of integral weight $k$ and character $\chi$ is a holomorphic function
$F:\widetilde{\mathcal D}_\Lambda \to \mathbb C$ satisfying
\[
F(tZ) = t^{-k} F(Z)\;\;\; \hbox{ and }\;\;\; F(gZ)=\chi(g)F(Z)
\]
for all $t\in\mathbb C^*$ and $g\in\Gamma$. For $n \leq 2$, we also require $F$ to be holomorphic at the cusps. For $n \geq 3$, this is automatic by Koecher's principle.
We denote the space of orthogonal modular forms by $\Mod_k(\Gamma,\chi)$ and write $\Mod_k(\Gamma)$ when $\chi$ is trivial. The homogeneity condition identifies modular forms with sections of the $k$-th power of the automorphic line bundle $\mathcal{L}$, twisted by the character. For the trivial character and sufficiently divisible $k$, this is a line bundle with class $k \lambda$. Note that if $-1\in \Gamma$ and $\chi(-1) \neq (-1)^k$, then $\Mod_k(\Gamma,\chi) = 0$.

Gritsenko--Hulek--Sankaran~\cite{GHS07HM} defined the \emph{Hirzebruch--Mumford (HM) volume} $\volHM(\Gamma)$ following the proportionality principle of Hirzebruch and Mumford. This volume determines the asymptotic dimension of the space of modular forms by
\begin{equation}\label{eq:HM-asyp}
\dim\Mod_k(\Gamma,\chi) = \frac{2}{n!}\volHM(\Gamma) k^n + O(k^{n-1}).
\end{equation}
This holds for each fixed character $\chi$ of finite order, with weights restricted to $(-1)^k=\chi(-1)$ when $-1\in\Gamma$~\cite{GHS07HM}*{Proposition~1.2}. 

We return to the case $\Gamma = \OrthStab^+(\Lambda)$ and consider NL divisors on $\mathcal F_\Lambda$. When several NL divisors $R_i=R_{m_i,\mu_i}$ occur, we write $K_i=K_{x_i}$, $\varepsilon_i =\varepsilon_{m_i,\mu_i}$, and $\Gamma_{K_i}=\Gamma_{K_{x_i}}$ for simplicity.
\begin{proposition}\label{prop:bigness}
Let $R_i=R_{m_i,\mu_i}$, $1\leq i\leq s$, be pairwise distinct NL divisors, and let $A =\lambda - \sum_i b_iR_i$ with $b_i\in\mathbb Q_{\geq0}$. Then the $\mathbb{Q}$-divisor $A$ on $\mathcal{F}_\Lambda$ is big if
	\begin{equation}\label{eq:HMbigcriterion}
		\sum_i\frac{\volHM(\Gamma_{K_i})}{\varepsilon_i\volHM(\Gamma)}
		\bigl((1+\varepsilon_ib_i)^n-1\bigr)<1.
	\end{equation}
\end{proposition}

Although $\mathcal{F}_\Lambda$ is not proper, the growth condition above still defines bigness~\cite{KP17}*{Definition~4.3 and Lemma~4.6}. The proof of Proposition~\ref{prop:bigness} follows that of~\cite{Ma17}*{Proposition~4.3}.

\begin{lemma}\label{lem:dim-bound-modular-forms}
In the situation of Proposition~\ref{prop:bigness}, let $a$ be a positive even integer such that $ab_i\in\mathbb Z$ for all $i$ and $a\lambda$ is a Cartier divisor class on $\mathcal F_\Lambda$, and let $k\in a\mathbb Z_{>0}$. Then
\begin{equation}\label{eq:dim-bound-modular-forms}
	h^0(\mathcal{F}_\Lambda, kA) \geq \dim \mathrm{M}_k (\Gamma) -\sum_i\sum_{j=0}^{kb_i-1}
	\dim\Mod_{k+\varepsilon_ij}(\Gamma_{K_i},\chi_{i,j})
\end{equation}
for certain characters $\chi_{i,j}$ of $\Gamma_{K_i}$ of finite order. For each $i$, at most two distinct characters $\chi_{i,j}$ occur.
\end{lemma}
\begin{proof}
Fix $i$ and an integer $j\geq0$. The space $H^0(\mathcal{F}_\Lambda, k\lambda - jR_i)$ is identified with the subspace of forms in $\Mod_k(\Gamma)$ that vanish to order at least $\varepsilon_ij$ along every hyperplane $\mathcal D_y$ lying over $R_i$. The quasi-pullback of such modular forms to $\mathcal{D}_{x_i}$ is defined by
\[
H^0(\mathcal{F}_\Lambda, k\lambda - jR_i) \to  \mathrm{M}_{k+\varepsilon_i j}(\Gamma_{K_i},\chi_{i,j}),\quad F \mapsto \frac{F}{(\cdot, x_i)^{\varepsilon_i j}}\Big|_{\widetilde{\mathcal D}_{x_i}},
\]
where $\widetilde{\mathcal D}_{x_i}$ is the affine cone over $\mathcal D_{x_i}$, and the character $\chi_{i,j}$ of $\Gamma_{K_i}$ comes from the factor $(\cdot, x_i)^{\varepsilon_i j}$. Indeed, every $g\in\operatorname{Stab}_\Gamma(\mathcal D_{x_i})$ satisfies $gx_i=\pm x_i$, and $\chi_{i,j}(g)=(\pm1)^{\varepsilon_ij}$. When $\varepsilon_i=2$, reflection invariance in even weight allows only even powers of the normal coordinate. Thus, if the quasi-pullback vanishes, $F$ vanishes to order at least $2j+2$. We therefore have an exact sequence
\[
0 \to  H^0(\mathcal{F}_\Lambda, k\lambda - (j+1)R_i) \to H^0(\mathcal{F}_\Lambda, k\lambda - jR_i) \to \mathrm{M}_{k+\varepsilon_ij}(\Gamma_{K_i},\chi_{i,j}).
\] 
Induction on $j$ gives $h^0(\mathcal{F}_\Lambda, k(\lambda - b_iR_i) ) \geq \dim \mathrm{M}_k (\Gamma) - \sum_{j=0}^{kb_i-1}\dim \mathrm{M}_{k+\varepsilon_i j}(\Gamma_{K_i}, \chi_{i,j})$.
Since the codimension of an intersection of subspaces is at most the sum of their codimensions, and $H^0(\mathcal F_\Lambda,kA)=\bigcap_iH^0(\mathcal F_\Lambda,k(\lambda-b_iR_i))$, this gives \eqref{eq:dim-bound-modular-forms}.
\end{proof}

\begin{proof}[Proof of Proposition~\ref{prop:bigness}]
Let $k$ tend to infinity through integers as in Lemma~\ref{lem:dim-bound-modular-forms}. Since only finitely many characters $\chi_{i,j}$ appear in \eqref{eq:dim-bound-modular-forms}, we can apply the asymptotic dimension formula \eqref{eq:HM-asyp} to $\Gamma$ and to each $\Gamma_{K_i}$. We obtain
\[
\begin{aligned}
	\sum_i\sum_{j=0}^{kb_i-1} \dim\Mod_{k+\varepsilon_ij}(\Gamma_{K_i},\chi_{i,j})&= \sum_i\sum_{j=0}^{kb_i-1}\left(\frac{2\volHM(\Gamma_{K_i})}{(n-1)!}(k+\varepsilon_ij)^{n-1}+O(k^{n-2})\right)\\
	&=\left(\sum_i \frac{2\volHM(\Gamma_{K_i})}{(n-1)!} \int_0^{kb_i}(k+\varepsilon_it)^{n-1}\,dt \right)+O(k^{n-1})\\
	&=\left(\sum_i\frac{2\volHM(\Gamma_{K_i})}{\varepsilon_in!}\bigl((1+\varepsilon_ib_i)^n-1\bigr) k^n \right)+O(k^{n-1}).
\end{aligned}
\]
Substituting this and \eqref{eq:HM-asyp} for $\Gamma$ into \eqref{eq:dim-bound-modular-forms}, we get
\[
h^0(\mathcal{F}_{\Lambda},kA) \geq\frac{2\volHM(\Gamma)}{n!}k^n
\left[1-\sum_i\frac{\volHM(\Gamma_{K_i})}{\varepsilon_i\volHM(\Gamma)}
\bigl((1+\varepsilon_ib_i)^n-1\bigr)\right]+O(k^{n-1}).
\]
By \eqref{eq:HMbigcriterion}, the bracket is positive, so $A$ is big.
\end{proof}

\begin{remark}
When $n=3$, the NL divisors are surfaces, and Koecher's principle does not apply to the quasi-pullbacks in Lemma~\ref{lem:dim-bound-modular-forms}. Their holomorphy at the cusps follows instead from the Fourier expansion at each cusp, as in~\cite{GHS2011}*{proof of Theorem~8.18}.
\end{remark}

\subsection{HM volumes and Hodge degree of Heegner divisors}
\label{sec:HMvolumes}
To apply Proposition~\ref{prop:bigness}, we need to compute the ratio
\[
\volHM(\Lambda, K_x) := \frac{\volHM(\Gamma_{K_x})}{\volHM(\widetilde{\mathrm{O}}^+(\Lambda))}
\]
for the relevant NL divisors $R_{m,\mu}$. There are two ways to compute this ratio. On the one hand, Gritsenko--Hulek--Sankaran~\cite{GHS07HM} give an explicit formula for $\volHM(\Gamma)$ for many arithmetic groups $\Gamma$, and hence for the ratio. On the other hand, the ratio is related to the Hodge degree of Heegner divisors, which can be read off from the Fourier coefficients of the Eisenstein series $E_{\Lambda}:=E_{1+\frac{n}{2},\rho^*_\Lambda}$.

For the K3 lattices $\Lambda_{2d}$ and the unimodular lattices $\II_{2,8r+2}$, we use the explicit formulae of~\cite{GHS07HM}*{Sections~3.3 and~3.5}
\begin{equation}\label{eq:HM-volume-K3-Uni}
	\begin{aligned}
		&\volHM(\OrthStab^+(\Lambda_{2d})) = \left(\frac{d}{2}\right)^{10}\prod_{p\mid d} (1 + p^{-10}) \cdot \frac{|B_2 B_4 \cdots B_{20}|}{20!!},\\
		&\volHM(\OrthStab^+(\II_{2,8r+2})) = 2^{-(4r+1)}\frac{B_2 B_4 \cdots B_{8r+2}}{(8r+2)!!} \cdot \frac{B_{4r+2}}{4r+2},
	\end{aligned}
\end{equation}
where the first formula holds for $d\geq2$ (for $d=1$, its right-hand side must be multiplied by $2$), $B_i$ denotes the $i$-th Bernoulli number, and $(2j)!!=2j\cdot(2j-2)\cdots 2$.

For general lattices, we use the second method. Let $\overline{\lambda}$ denote the canonical extension of $\lambda$ to the Baily--Borel compactification $\overline{\mathcal F_\Lambda}^{\mathrm{BB}}$, and let $\overline {A}$ denote the closure in $\overline{\mathcal F_\Lambda}^{\mathrm{BB}}$ of a prime divisor $A$ on $\mathcal F_\Lambda$. Recall that the \emph{normalized Hodge degree} of $A$ is defined by
\begin{equation}\label{eq:Hodge-degree}
	\deg_\lambda(A)= \frac{\overline A\cdot\overline\lambda^{\,n-1}}
	{\overline\lambda^{\,n}}.
\end{equation}
Since the boundary of $\overline{\mathcal F_\Lambda}^{\mathrm{BB}}$ has codimension at least two (as $n\geq3$), taking closures of divisors respects linear equivalence, so $\deg_\lambda$ is well defined on divisor classes. As $\overline{\lambda}$ is ample on $\overline{\mathcal F_\Lambda}^{\mathrm{BB}}$, the Hodge degree is positive on every nonzero effective divisor on $\mathcal{F}_\Lambda$. For sufficiently divisible $k$, sections of $k\overline{\lambda}$ are modular forms of weight $k$ for $\Gamma$. Comparing the growth of $h^0(\overline{\mathcal F_\Lambda}^{\mathrm{BB}},k\overline{\lambda})$ with \eqref{eq:HM-asyp} gives $\overline{\lambda}^n=2\volHM(\Gamma)$. If $A = R_{m,\mu}$ is an NL divisor, then pulling back to the Baily--Borel compactification of its normalization $\mathcal D_x/\Gamma_{K_x}$ gives $\overline{A} \cdot \overline{\lambda}^{n-1} = \overline{\lambda}_{K_x}^{n-1} = 2 \volHM(\Gamma_{K_x})$, where $\overline{\lambda}_{K_x}$ denotes the canonical Hodge class there. Thus $\deg_\lambda(R_{m,\mu})=\volHM(\Lambda,K_x)$.

By Mumford's theory of good metrics on arithmetic quotients~\cite{Mum77}, the intersection numbers $\overline{\lambda}^n$ and $\overline{R_{m,\mu}}\cdot \overline{\lambda}^{n-1}$ can be computed as integrals of invariant differential forms. Bruinier--K\"uhn~\cite{BK02} and Kudla~\cite{Kud03} computed these integrals explicitly and related them to the Fourier coefficients of $E_\Lambda:= E_{1+\frac{n}{2},\rho^*_\Lambda}$. By~\cite{BK02}*{Proposition~4.8}, we have
\begin{equation}\label{eq:Eisenstein-degree}
	\deg_\lambda(H_{m,\mu})=-c_{m,\mu}(E_\Lambda),\;\;\; \hbox{ and hence }\;\;\; \deg_\lambda(P_{m,\mu})=-p_{m,\mu}(E_\Lambda).
\end{equation}
Since $P_{m,\mu} = \frac{\eta_\mu}{\varepsilon_{m,\mu}} R_{m,\mu}$ by \eqref{eq:prim-red-relation}, this implies that
\begin{equation}\label{eq:HMratio}
	\volHM(\Lambda, K_x) = -\frac{\varepsilon_{m,\mu}}{\eta_\mu}\, p_{m,\mu}(E_\Lambda).
\end{equation}

\begin{example}\label{ex:HM-unimodular}
Let $\Lambda = \mathrm{II}_{2,8r+2}$. Its discriminant group is trivial, and so is its associated Weil representation. Hence $E_\Lambda$ is the classical Eisenstein series $E_{4r+2} = 1 - \frac{8r+4}{B_{4r+2}}\sum_{m\geq1}\sigma_{4r+1}(m)q^m$. Consider the NL divisor $R_{1,0}$. Here the associated $x$ is a primitive vector of $\mathrm{II}_{2,8r+2}$ with $(x,x) = -2$, for instance $x=e-f$ for a standard basis $e,f$ of a copy of $\mathrm U$, and $K_x\cong \mathrm{U}\oplus\langle 2 \rangle \oplus \mathrm{E}_8(-1)^{\oplus r}$. Since $\sigma_x\in\Orthonal^+(\Lambda)=\Gamma$, $R_{1,0}$ is a component of the branch divisor of $\mathcal{F}_{\mathrm{II}_{2,8r+2}}$, so $\varepsilon_{1,0}=2=\eta_0$. Hence $P_{1,0}=R_{1,0}$ by \eqref{eq:prim-red-relation}, and \eqref{eq:HMratio} gives $\volHM(\mathrm{II}_{2,8r+2}, K_x) = \frac{8r+4}{B_{4r+2}}$.
\end{example}

\section{Separating the effective and NL cones}
\label{sec:separation}
Throughout this section, $\Lambda$ is an even lattice of signature $(2,n)$ with $n\geq3$ that splits off $\mathrm U^{\oplus2}$. As mentioned in the introduction, to separate the NL and effective cones of $\mathcal F_\Lambda$, we look for an effective divisor class of the form $A=\lambda-\sum_i b_iR_{m_i,\mu_i}$ that lies outside the NL cone, where the $R_{m_i,\mu_i}$ are distinct NL divisors and $b_i\in\mathbb Q_{>0}$. Proposition~\ref{prop:bigness} provides a sufficient condition for $A$ to be big and hence effective. To show that such a class lies outside $\EffNL(\mathcal F_\Lambda)$, we seek a linear functional $\varphi$ on $\PicR(\mathcal{F}_\Lambda)$ that is nonnegative on the NL cone and satisfies $\varphi(A)<0$. 

Put $k=1+n/2$. By Theorem~\ref{thm:IsoPicMod} and double duality, every linear functional $\varphi: \PicQ(\mathcal F_\Lambda) \to \mathbb{Q}$ corresponds to a unique almost cusp form $\mathfrak{L}_\varphi\in\mathrm{Mod}^\circ_{k,\rho^*_\Lambda}(\mathbb Q)$ such that
\[
\varphi(A) = \Psi_{\Lambda}^{-1}(A)(\mathfrak{L}_\varphi)\;\;\; \hbox{ for all }\;\;\; A \in \PicQ(\mathcal{F}_\Lambda).
\]
By extending scalars, we use the same identification over $\mathbb R$.  As discussed in Section~\ref{sec:HMvolumes}, the functional corresponding to $-E_\Lambda$ is the normalized Hodge degree $\deg_\lambda$, which cannot separate the NL and effective cones. We therefore perturb $-E_\Lambda$ by another almost cusp form $G$. We start from $-E_\Lambda$ because its functional is already positive on all NL divisors and has been studied extensively, which makes it the most natural starting point. The following proposition gives conditions under which the functional associated to $-E_\Lambda+G$ separates the two cones.

\begin{proposition}\label{prop:separation}
	Let $\Lambda=\mathrm U^{\oplus2}\oplus\Lambda_0$ be an even lattice of signature $(2,n)$ with $n\geq3$. Let $A=\lambda-\sum_i b_iR_{m_i,\mu_i}$, where the $R_{m_i,\mu_i}$ are distinct NL divisors and $b_i\in\mathbb Q_{>0}$, and let $G$ be an almost cusp form with real Fourier coefficients. Assume that 
	\begin{equation}\label{eq:sep-condition-pos-NL}
		p_{m,\mu}(-E_\Lambda+G)=-p_{m,\mu}(E_\Lambda)+p_{m,\mu}(G)\geq0
	\end{equation}
	for every positive admissible pair $(m,\mu)$, and
	\begin{equation}\label{eq:sep-condition-HMvol}
		\sum_i\frac{\volHM(\Lambda, K_i)}{\varepsilon_i}\left((1+\varepsilon_ib_i)^n-1\right) = \sum_i \frac{-p_{m_i,\mu_i}(E_\Lambda)}{\eta_{\mu_i}}\left((1+\varepsilon_ib_i)^n-1\right) < 1,
	\end{equation}
	and
	\begin{equation}\label{eq:sep-condition-neg-Eff}
		\Psi_\Lambda^{-1}(A)(-E_\Lambda+G)
		=1-c_{0,0}(G)-\sum_i\frac{b_i\varepsilon_{m_i,\mu_i}}{\eta_{\mu_i}}\,
		p_{m_i,\mu_i}(-E_\Lambda+G)<0.
	\end{equation}
	Then $A\in \Eff(\mathcal{F}_\Lambda)\setminus\EffNL(\mathcal{F}_\Lambda)$. We refer to $G$ as a \emph{perturbation} of $-E_\Lambda$.
\end{proposition}
\begin{proof}
	Let $\varphi$ be the linear functional associated to $-E_\Lambda+G$. Since primitive Heegner divisors generate the NL cone, \eqref{eq:sep-condition-pos-NL} says that $\varphi$ is nonnegative on the NL cone. By Proposition~\ref{prop:bigness}, condition \eqref{eq:sep-condition-HMvol} implies that $A$ is big and hence effective. Condition \eqref{eq:sep-condition-neg-Eff} implies $\varphi(A)<0$. Together, these show that $A\in \Eff(\mathcal{F}_\Lambda)\setminus\EffNL(\mathcal{F}_\Lambda)$.
\end{proof}

Proposition~\ref{prop:separation} is already useful when $A=\lambda-bR$, where $R=R_{m,\mu}$ is a single NL divisor. Suppose that \eqref{eq:sep-condition-pos-NL} holds and let $\varphi$ be the functional corresponding to $-E_\Lambda+G$. Let $\varepsilon=\varepsilon_{m,\mu}$ and assume that $\varphi(R) = \frac{\varepsilon}{\eta_\mu}\bigl(-p_{m,\mu}(E_\Lambda) + p_{m,\mu}(G)\bigr) > 0$. Then the class $A$ is effective but not in the NL cone whenever
\begin{equation}\label{eq:NL-Eff-bound-Fix-functional}
	b^{\mathrm{NL}}_\varphi(R):=\frac{\varphi(\lambda)}{\varphi(R)} < b < \frac{\bigl(1+\varepsilon/\deg_\lambda(R)\bigr)^{1/n}-1}{\varepsilon}=:b^{\mathrm{eff}}(R).
\end{equation}
Here $b^{\mathrm{eff}}(R)$ does not depend on $\varphi$. This simple strategy is carried out for the unigonal divisor $U_d$ in the K3 case (Theorem~\ref{thm:K3-large-degree}) and for $R_{1,0}$ in the unimodular and large discriminant cases (Theorems~\ref{thm:uni-main} and~\ref{thm:sec6-fixed-dimension}). For given $R$ and $G$, however, it may happen that $b^{\mathrm{eff}}(R)<b^{\mathrm{NL}}_\varphi(R)$. In that case, the method says nothing about the two cones along the ray $\lambda-bR$. This is why some cases remain open in our theorems. In the large dimension case (Proposition~\ref{prop:short-length-separation}), we will use the full strength of Proposition~\ref{prop:separation}.

In all cases studied in this paper, the proof roughly goes as follows: we first prove bounds of the form
\[
C_\Lambda m^{\frac{n}{2}}\geq-p_{m,\mu}(E_\Lambda)\geq C_\Lambda' m^{\frac{n}{2}} \qquad \hbox{ and } \qquad p_{m,\mu}(G) \geq - C_\Lambda'' m^{\frac{n}{2}}
\]
with positive constants $C_\Lambda$, $C_\Lambda'$ and $C_\Lambda''$ that depend only on $\Lambda$ and are explicit in $n$ and $D$. All three bounds involve the same power $m^{k-1}$ as the Fourier coefficients of Eisenstein series of weight $k=1+\frac{n}{2}$. The two lower bounds give \eqref{eq:sep-condition-pos-NL} whenever $C_\Lambda'\geq C_\Lambda''$. The upper bound controls the left-hand side of \eqref{eq:sep-condition-HMvol} and hence restricts the choice of the $b_i$. The key is to construct a perturbation $G$ whose primitive coefficients at the indices $(m_i,\mu_i)$ are sufficiently large to achieve \eqref{eq:sep-condition-neg-Eff} for some $b_i$ satisfying \eqref{eq:sep-condition-HMvol}, while preserving \eqref{eq:sep-condition-pos-NL} at every positive admissible pair. 

In the rest of this section, we collect some facts about modular forms for later use. In Section~\ref{sec3:Eisenstein-series}, we recall a formula for $-c_{m,\mu}(E_\Lambda)$ and some known bounds, and derive more explicit estimates under additional assumptions on $\Lambda$. In Section~\ref{sec3:theta}, we recall theta series of positive definite lattices and how to use them to construct modular forms in $\mathrm{Mod}^\circ_{k,\rho^*_\Lambda}$, which we use in Sections~\ref{sec:K3} and~\ref{sec:large-dimension}.

\subsection{Eisenstein series}
\label{sec3:Eisenstein-series}
We put $C_n=(2\pi)^{1+n/2}/\Gamma(1+n/2)$, where $\Gamma$ denotes the gamma function. We first recall a formula of Bruinier--Kuss~\cite{BK01} for the Fourier coefficients of $E_\Lambda$. For a positive admissible pair $(m,\mu)$ and an integer $a\geq1$, choose a lift $\widetilde\mu\in\Lambda^\vee$ of $\mu$ and put
\begin{equation}\label{eq:local-representation-number}
N_{m,\mu}^\Lambda(a)=
\#\{x\in\Lambda/a\Lambda:
\mathrm{q}_\Lambda(x+\widetilde\mu)+m\equiv0\pmod a\}.
\end{equation}
The left-hand side of this congruence is integer-valued because $(\widetilde\mu,\Lambda)\subset\mathbb Z$ and $\mathrm{q}_\Lambda(\widetilde\mu)+m\in\mathbb Z$. Changing the lift translates $x$, so $N_{m,\mu}^\Lambda(a)$ is well defined. For a prime $p$, the \emph{local representation density} is
\begin{equation}\label{eq:local-density}
\alpha_{\Lambda,p}(m,\mu)=\lim_{\nu\to\infty}
p^{-\nu(n+1)}N_{m,\mu}^\Lambda(p^\nu).
\end{equation}
Note that the normalized counts on the right-hand side of \eqref{eq:local-density} stabilize~\cite{BK01}*{Lemma~5}. More precisely, if $d_\mu$ is the order of $\mu$ in $A_\Lambda$ and $v_p$ is the $p$-adic valuation, then
\[
\alpha_{\Lambda,p}(m,\mu)=p^{-\nu(n+1)}N_{m,\mu}^\Lambda(p^\nu)
\qquad\text{for all }\nu\geq1+2v_p(2md_\mu).
\]
By~\cite{BK01}*{Proposition~4 and equations~(21)--(22)}, we have
\begin{equation}\label{eq:EisCoeff}
-c_{m,\mu}(E_\Lambda)=\frac{C_n}{\sqrt {D}}\,m^{n/2}\prod_p\alpha_{\Lambda,p}(m,\mu).
\end{equation}

\begin{lemma}\label{lem:prim-eis-coeff-2U}
	For every positive admissible pair $(m,\mu)$, we have
	\begin{equation}\label{eq:Eisenstein-lower}
		\begin{aligned}
			&-c_{m,\mu}(E_\Lambda)\geq\frac{C_n}{\zeta(2)\sqrt {D}}\,m^{n/2}>0,\\
			&-p_{m,\mu}(E_\Lambda)\geq\frac{C_n}{10\sqrt {D}}\,m^{n/2}.
		\end{aligned}
	\end{equation}
\end{lemma}
\begin{proof}
By~\cite{BM19}*{Lemma~2.6}, the two hyperbolic planes give $\alpha_{\Lambda,p}(m,\mu)\geq1-p^{-2}$ for every prime $p$. Taking the product of these bounds in \eqref{eq:EisCoeff} gives the first inequality. The proof of~\cite{BM19}*{Proposition~4.5}, in the explicit form given in~\cite{BBFW25}*{Theorem~3.7}, gives
\[
\frac{-p_{m,\mu}(E_\Lambda)}{-c_{m,\mu}(E_\Lambda)}
\geq 1-\frac12\left(
\prod_p\left(1+\frac1{p(p-1)}\right)
-\prod_p\left(1-\frac1{p(p-1)}\right)\right) \approx 0.215179\dots>0.
\]
Since $0.215/\zeta(2)\approx 0.130704\dots >1/10$, the second inequality follows.
\end{proof}

For the K3 and large dimension cases, we need a sharper lower bound. If $\Lambda$ splits off copies of $\mathrm E_8(-1)$, each copy supplies four additional hyperbolic planes over $\mathbb Z_p$ for every prime $p$, which improves the bounds on the local densities of $\Lambda$. We first compute representation numbers modulo $p^\nu$ of a sum of $r$ hyperbolic planes.
\begin{lemma}\label{lem:rep-number-rU}
	Let $r\geq2$ be an integer, let $p$ be a prime, and take $a\in\mathbb Z$ and $\nu\in\mathbb Z_{\geq1}$. Put
	\[
	N_a^{\mathrm{U}^{\oplus r}}(p^\nu)=\#\left\{x\in\mathrm{U}^{\oplus r}/p^\nu\mathrm{U}^{\oplus r}:\frac{(x,x)}{2}\equiv a\pmod{p^\nu}\right\},
	\]
	and let $t=v_p(a)$, with $v_p(0)=+\infty$. Then
	\begin{equation}\label{eq:rUcounting}
		p^{-(2r-1)\nu}N_a^{\mathrm{U}^{\oplus r}}(p^\nu)=
		\begin{cases}
			(1-p^{-r})\displaystyle\sum_{j=0}^{t}p^{-(r-1)j},&\nu>t,\\[6pt]
			(1-p^{-r})\displaystyle\sum_{j=0}^{\nu-1}p^{-(r-1)j}
			+p^{-(r-1)\nu},&\nu\leq t.
		\end{cases}
	\end{equation}
	In particular, for all $a$ and $\nu$, we get the uniform bound
	\begin{equation}\label{eq:CountRU}
		1-p^{-r}\leq p^{-\nu(2r-1)}N_a^{\mathrm{U}^{\oplus r}}(p^\nu)
		\leq\frac{1-p^{-r}}{1-p^{-(r-1)}}.
	\end{equation}
\end{lemma}
\begin{proof}
For $r=2$, this is~\cite{BM19}*{Lemma~2.4}, and its proof applies verbatim to every $r\geq2$.
\end{proof}

\begin{corollary}\label{cor:CountRE8}
	Let $r\geq0$ and let $\Lambda=\mathrm{U}^{\oplus2}\oplus\mathrm{E}_8(-1)^{\oplus r}\oplus L_0$ be an even lattice of signature $(2,n)$. Then for every positive admissible pair $(m,\mu)$, every prime $p$ and every $\nu\geq1$, we have
	\begin{equation}\label{eq:CountRE8}
	1-p^{-(4r+2)}\leq p^{-\nu(n+1)}N_{m,\mu}^\Lambda(p^\nu)\leq\frac{1-p^{-(4r+2)}}{1-p^{-(4r+1)}}.
	\end{equation}
	Consequently, if $r\geq 1$, we get
	\begin{equation}\label{eq:Fourier-coeff-Eis-rE8}
	\frac{C_n}{\zeta(4r+2)\sqrt {D}}\,m^{n/2}\leq-c_{m,\mu}(E_\Lambda)\leq\frac{\zeta(4r+1)}{\zeta(4r+2)}\cdot\frac{C_n}{\sqrt {D}}\,m^{n/2},
	\end{equation}
	and
	\begin{equation}\label{eq:primFourier-coeff-Eis-rE8}
		-p_{m,\mu}(E_\Lambda)\geq\frac{C_n}{\sqrt{D}}\left(\frac{1}{\zeta(4r+2)}-\bigl(\zeta(8r+2)-1\bigr)\frac{\zeta(4r+1)}{\zeta(4r+2)}\right)m^{n/2}.
	\end{equation}
	The constant in parentheses tends to $1$ as $r\to\infty$.
\end{corollary}
\begin{proof}
	Since $\mathrm E_8(-1)\otimes\mathbb Z_p\cong\mathrm U^{\oplus4}\otimes\mathbb Z_p$ for every prime $p$, there is an isometry $\Lambda\otimes\mathbb Z_p\cong(\mathrm U^{\oplus(4r+2)}\oplus L_0)\otimes\mathbb Z_p$ fixing $L_0$. Reducing it modulo $p^\nu$ gives $N_{m,\mu}^\Lambda(p^\nu)=N_{m,\mu}^{\mathrm U^{\oplus(4r+2)}\oplus L_0}(p^\nu)$, and the proof of~\cite{BM19}*{Lemma~2.6}, with \eqref{eq:CountRU} for $\mathrm U^{\oplus(4r+2)}$, gives \eqref{eq:CountRE8}. For $r\geq1$, taking the product over $p$ in \eqref{eq:EisCoeff} gives \eqref{eq:Fourier-coeff-Eis-rE8}. For \eqref{eq:primFourier-coeff-Eis-rE8}, note that $A_\Lambda\cong A_{L_0}$ is generated by at most $\rk(L_0)=n-2-8r$ elements, so $A_\Lambda[t]=\{\delta\in A_\Lambda:t\delta=0\}$ satisfies $|A_\Lambda[t]|\leq t^{n-2-8r}$. In the M\"obius sum \eqref{eq:primitive-coefficient-def} for $-p_{m,\mu}(E_\Lambda)$, we keep the term $t=1$ and bound the terms with $t\geq2$, each of which involves at most $|A_\Lambda[t]|$ classes $\delta$. Since $-c_{m',\delta}(E_\Lambda)\geq0$ whenever $m'>0$, we obtain
	\begin{align*}
		-p_{m,\mu}(E_\Lambda)
		&\geq -c_{m,\mu}(E_\Lambda)-\sum_{t \geq2}\ \sum_{\substack{\delta\in A_\Lambda\\ t \delta=\mu}}\bigl(-c_{m/t^2,\delta}(E_\Lambda)\bigr)\\
		&\geq\frac{C_n}{\sqrt {D}}\,m^{n/2}\left(\frac{1}{\zeta(4r+2)}-\frac{\zeta(4r+1)}{\zeta(4r+2)}\sum_{t \geq2} t^{n-(8r+2)}t^{-n}\right)\\
		&\geq \frac{C_n}{\sqrt {D}}\left(\frac{1}{\zeta(4r+2)}-\bigl(\zeta(8r+2)-1\bigr)\frac{\zeta(4r+1)}{\zeta(4r+2)}\right)m^{n/2}.
	\end{align*}
\end{proof}

\begin{remark}\label{rem:eis-coeff-primcoeff}
An upper bound for $-c_{m,\mu}(E_\Lambda)$ also bounds $-p_{m,\mu}(E_\Lambda)$, as $-c_{m,\mu}(E_{\Lambda})$ is the sum of the numbers $-p_{m/t^2,\delta}(E_{\Lambda})$, all of which are positive by \eqref{eq:Eisenstein-lower}.
\end{remark}

\subsection{Theta series}
\label{sec3:theta}
The Weil representation associated to $\Lambda$ depends only on the finite quadratic module $(A_\Lambda,\bar{\mathrm q}_\Lambda)$. If there is an even positive definite lattice $L$ satisfying
\[
(A_L,\bar{\mathrm q}_L)\cong(A_\Lambda,-\bar{\mathrm q}_\Lambda),
\]
then we have
\[
\mathrm{Mod}_{k,\rho_L} \cong \mathrm{Mod}_{k,\rho_\Lambda^*}.
\]
We fix such an isomorphism whenever we use the auxiliary lattice $L$ to construct forms in $\mathrm{Mod}_{k,\rho_\Lambda^*}$.

For an even positive definite lattice $L$, the theta series of $L$ and of its cosets $\mu+L$, $\mu\in A_L$, are
\[
\theta_L(\tau)=\sum_{x\in L}q^{\mathrm q_L(x)},\qquad
\theta_{\mu+L}(\tau)=\sum_{x\in\mu+L}q^{\mathrm q_L(x)}
\quad(\mu\in A_L).
\]
Since $L$ is positive definite, each series converges normally on $\mathbb H$. By~\cite{Bor98}*{Theorem~4.1}, these theta series assemble into a vector-valued modular form of weight $\frac{\rk L}{2}$ and type $\rho_L$
\[
\Theta_L(\tau)=\sum_{\mu\in A_L}\theta_{\mu+L}(\tau)\mathfrak e_\mu
\in\mathrm{Mod}_{\frac{\rk L}{2},\rho_L}.
\]

\begin{example}\label{ex:theta-E8}
The theta series of the even unimodular positive definite lattice $\mathrm E_8$ is
\[
\Theta_{\mathrm E_8}=\sum_{y\in\mathrm E_8}q^{\mathrm q(y)}
=E_4=1+240\sum_{m\geq1}\sigma_3(m)q^{m}.
\]
Thus $\#\{y\in\mathrm E_8:\mathrm q(y)=m\}=240\,\sigma_3(m)$ for every integer $m \geq1$, and $\Theta_{\mathrm E_8^{\oplus r}}=E_4^r$.
\end{example}

Via the fixed isomorphism $\mathrm{Mod}_{k,\rho_L}\cong\mathrm{Mod}_{k,\rho_\Lambda^*}$, we use the same Fourier indices $(m,\mu)$ for $L$ and $\Lambda$. For an admissible pair $(m,\mu)$, we denote the representation numbers by
\[
\begin{aligned}
r_L(m,\mu)&=\#\{x\in\mu+L:\mathrm q_L(x)=m\},\\
r_L^{\mathrm{prim}}(m,\mu)&=\#\{x\in\mu+L:\mathrm q_L(x)=m,\ x\text{ primitive in }L^\vee\}.
\end{aligned}
\]
Then $c_{m,\mu}(\Theta_L)=r_L(m,\mu)$ by definition, so the coefficients of $\Theta_L$ are nonnegative integers. Its constant term is $\mathfrak e_0$.

\begin{lemma}\label{lem:theta-primitive}
For every positive admissible pair $(m,\mu)$, we have
$p_{m,\mu}(\Theta_L)=r_L^{\mathrm{prim}}(m,\mu)$.
\end{lemma}
\begin{proof}
Let $S_{m,\mu}=\{v\in\mu+L:\mathrm q_L(v)=m\}$. For $t\geq1$, multiplication by $t$ gives a bijection from the disjoint union of the sets $S_{m/t^2,\delta}$, for $t\delta=\mu$, onto $S_{m,\mu}\cap tL^\vee$. Every $v\in S_{m,\mu}$ is nonzero, so there is a unique decomposition $v=g(v)v_0$ with $g(v)\geq1$ and $v_0$ primitive in $L^\vee$. Since $S_{m,\mu}$ is finite and $v\in tL^\vee$ precisely when $t\mid g(v)$, the definition of $p_{m,\mu}$ gives
\[
p_{m,\mu}(\Theta_L)
=\sum_{v\in S_{m,\mu}}\sum_{t\mid g(v)}\mu(t)
=\#\{v\in S_{m,\mu}:g(v)=1\}.
\]
This is $r_L^{\mathrm{prim}}(m,\mu)$.
\end{proof}

We construct perturbations from theta series as follows. Set $w=1+\frac{n-\rk L}{2}$, which is an even integer by the choice of $L$. Then for every scalar modular form $f$ of weight $w$ for $\SL_2(\mathbb Z)$, $f\Theta_L$ has weight $k=1+\frac n2$ and type $\rho_L$. Moreover, $f\Theta_L\in\mathrm{Mod}_{k,\rho_L}^\circ$, since the constant term of $\Theta_L$ is $\mathfrak e_0$.

\begin{example}\label{ex:K3-Theta}
For the K3 lattice $\Lambda_{2d}$ of Example~\ref{ex:moduliK3}, take $L=\langle2d\rangle=\mathbb Z\ell'$. The identification of discriminant groups is given by
\[
(A_L,\bar{\mathrm q}_L)\longrightarrow(A_{\Lambda_{2d}},-\bar{\mathrm q}_{\Lambda_{2d}}),
\qquad
\frac{\ell'}{2d}+L\longmapsto\ell_*=\frac{\ell}{2d}+\Lambda_{2d}.
\]
The form $\Theta_L$ has weight $1/2$. The primitive vectors of $L^\vee$ are $\pm\ell'/(2d)$, both with $\mathrm q_L$-value $1/(4d)$. Lemma~\ref{lem:theta-primitive} therefore gives
\[
p_{m,\mu}(\Theta_L)=
\begin{cases}
1 & d\geq2,\quad m=1/(4d),\quad\mu\in\{\ell_*,-\ell_*\},\\
2 & d=1,\quad m=1/4,\quad\mu=\ell_*,\\
0 & \text{otherwise}.
\end{cases}
\]
\end{example}

The following estimate will be used in Section~\ref{sec:large-dimension} to bound the Fourier coefficients of auxiliary theta series.
\begin{lemma}\label{lem:theta-representation-bound}
Let $L$ be an even positive definite lattice. For every integer $a\geq1$, we have
\[
r_L(a,0) = \#\{x\in L:\mathrm q_L(x) = a\}\leq(1+2\sqrt a)^{\rk L}.
\]
\end{lemma}
\begin{proof}
We use the classical congruence argument of Minkowski, see, for example,~\cite{Henk02}*{Lemma~2.1}. Put $N=\lfloor2\sqrt a\rfloor+1$. If distinct vectors $x,y\in L$ with $\mathrm q_L(x),\mathrm q_L(y)\leq a$ were congruent modulo $NL$, then $z=(x-y)/N$ would be a nonzero vector of $L$ with $\sqrt{(z,z)}\leq2\sqrt{2a}/N<\sqrt2$. This is impossible, since $L$ is even and positive definite. Thus reduction modulo $NL$ is injective on the vectors with $\mathrm q_L(x)\leq a$, and there are at most $|L/NL|=N^{\rk L}\leq(1+2\sqrt a)^{\rk L}$ such vectors.
\end{proof}

\section{The K3 case}
\label{sec:K3}
Let $\Lambda_{2d} = \mathrm{U}^{\oplus2}\oplus\mathrm{E}_8(-1)^{\oplus2}\oplus\langle -2d\rangle$ be the primitive lattice for quasi-polarized K3 surfaces of degree $2d$ as in Example~\ref{ex:moduliK3}. We apply Proposition~\ref{prop:separation} to divisor classes of the form $\lambda-bU_d$, where $U_d:=R_{1/(4d),\ell_*}$ with $\ell_*=\frac{\ell}{2d} + \Lambda_{2d}$. The divisor $U_d$ is the image of $\mathcal D_x$ for $x=\ell/(2d)\in\Lambda_{2d}^\vee$. We have
\[
\Lambda_{2d}=K_x\oplus\mathbb Z\ell, \;\;\; \hbox{ where }\;\;\; K_x=\mathrm U^{\oplus2}\oplus\mathrm E_8(-1)^{\oplus2}.
\]
Every $g\in\Orthonal^+(K_x)$ extends by the identity on $\mathbb Z\ell$ to an element of $\OrthStab^+(\Lambda_{2d})$, so $\Gamma_{K_x}=\Orthonal^+(K_x)$. Moreover, $-\sigma_\ell\in\OrthStab^+(\Lambda_{2d})$, so $U_d$ is an irreducible component of the branch divisor of $\pi\colon\mathcal{D}_{\Lambda_{2d}} \to \mathcal{F}_{2d}$ (see Section~\ref{sec:HeegnerNL}). Since $\ell_*$ has order $2d$, \eqref{eq:prim-red-relation} gives
\[
P_{1/(4d),\ell_*}=
\begin{cases}
	U_d/2,& d\geq2,\\
	U_d,& d=1.
\end{cases}
\]
We use this divisor because it exists in every degree, the orthogonal complement of its defining vector is $\II_{2,18}$, whose HM volume is easy to compute, and it spans an extremal ray of the pseudo-effective cone of $\mathcal{F}_{2d}$~\cite{BFZ25}.

It is worth noting that, geometrically, $U_d$ is the \emph{unigonal divisor}, which parametrizes quasi-polarized K3 surfaces $(S,H)$ admitting a class $F\in\Pic(S)$ with $F^2=0$ and $H\cdot F=1$. For a general member, $F$ can be chosen as the fiber class of an elliptic fibration $S\to\mathbb P^1$ with section $s_0$, and $H=s_0+(d+1)F$~\cite{FR20}*{Section~9.1}.

Set $c_d:=\volHM(\Lambda_{2d},K_x)$. Since $\dim\mathcal F_{2d}=19$, Proposition~\ref{prop:bigness} shows that $\lambda-bU_d$ is big, hence effective, for every $b\in\mathbb Q_{\geq0}$ satisfying
\begin{equation}\label{eq:K3-effective}
\frac{c_d}{2}\bigl((1+2b)^{19}-1\bigr)<1 \iff 	b<b_d:=\frac{(1+2/c_d)^{1/19}-1}{2}.
\end{equation}
Applying \eqref{eq:HM-volume-K3-Uni} to $K_x\cong\II_{2,18}$ and $\Lambda_{2d}$, and using $B_{10}=5/66$ and $|B_{20}|=174611/330$, we get
\begin{equation}\label{eq:K3-ratio-cd}
c_d=\frac{100}{174611\,d^{10}\prod_{p\mid d}(1+p^{-10})}\quad(d\geq2),
\qquad c_1=\frac{50}{174611}.
\end{equation}
For $d=1$, the ambient volume has the extra factor $2$ as in \eqref{eq:HM-volume-K3-Uni}. Note that the product in \eqref{eq:K3-ratio-cd} lies between $1$ and $\prod_p(1+p^{-10})=\zeta(10)/\zeta(20)$. Hence $c_d^{-1}\asymp d^{10}$ and $b_d\asymp d^{10/19}$.

\subsection{Separation from the NL cone}
\subsubsection*{Large degrees}
For large $d$, we perturb $-E_{\Lambda_{2d}}$ by a multiple of $E_{10}\Theta_L$, where $\Theta_L$ is as in Example~\ref{ex:K3-Theta} and $E_{10}$ is the classical Eisenstein series of weight $10$.
\begin{lemma}\label{lem:K3-theta-estimation}
	For $d\geq7$ and every positive admissible pair $(m,\mu)$, we have
	\begin{equation}\label{eq:K3-theta-perturbation}
		p_{m,\mu}(E_{10}\Theta_L)\geq-264\,\zeta(18)\,m^{19/2}.
	\end{equation}
\end{lemma}
\begin{proof}
	As $E_{10}=1-264\sum_{a\geq1}\sigma_9(a)q^a$, we may write
	\[
	E_{10}\Theta_L=\Theta_L-F_d,\qquad
	F_d=264\Bigl(\sum_{a\geq1}\sigma_9(a)q^a\Bigr)\Theta_L.
	\]
	Write $\mu=j_\mu\ell_*$, with $0\leq j_\mu<2d$. A vector $x=j\ell'/(2d)$ in $L^\vee$ has $\mathrm q_L(x)=j^2/(4d)$ and class $j\ell_*$. Thus
	\[
	c_{m,\mu}(F_d)=264\sum_{\substack{j\equiv j_\mu\bmod 2d\\a_j\geq1}}\sigma_9(a_j),
	\qquad a_j=m-\frac{j^2}{4d}.
	\]
	Note that for these $j$, admissibility gives $a_j\in\mathbb Z$. If $m<1$, the coefficient vanishes. For $m\geq1$, we show that $c_{m,\mu}(F_d)\leq264\,m^{19/2}$.
	
	Suppose first that $m<d/4$. The condition $a_j\geq1$ implies $|j|<2\sqrt{dm}<d$, so at most one $j$ in the given residue class contributes. If $a_j=1$, then $\sigma_9(a_j)=1\leq m^{19/2}$. If $a_j\geq2$, then
	\[
	\sigma_9(a_j)\leq\zeta(9)a_j^9<\sqrt2\,a_j^9\leq a_j^{19/2}\leq m^{19/2}.
	\]
	Now suppose $m\geq d/4$. Put $f(x)=(\max\{1-x^2,0\})^9$. Since $\sigma_9(a)\leq\zeta(9)a^9$ for every $a\geq1$,
	\[
	c_{m,\mu}(F_d)\leq264\,\zeta(9)m^9
	\sum_{j\equiv j_\mu\bmod 2d} f\Bigl(\frac{j}{2\sqrt{dm}}\Bigr).
	\]
	The arguments of $f$ form an arithmetic progression with common difference $h=\sqrt{d/m}$. As $f$ is nonnegative, nondecreasing on $(-\infty,0]$ and nonincreasing on $[0,\infty)$, comparison with an integral gives
	\[
	\sum_{j\equiv j_\mu\bmod 2d} f\Bigl(\frac{j}{2\sqrt{dm}}\Bigr)
	\leq 1+\frac1h\int_{\mathbb R} f(x)\,dx
	\leq 1+\frac{\sqrt\pi}{3}\sqrt{\frac md},
	\]
	where the last inequality follows from $f(x)\leq e^{-9x^2}$. As $m\geq d/4$ and $d\geq7$, we obtain
	\[
	\frac{c_{m,\mu}(F_d)}{264\,m^{19/2}}
	\leq \zeta(9)\Bigl(\frac1{\sqrt m}+\frac{\sqrt\pi}{3\sqrt d}\Bigr)
	\leq\frac{\zeta(9)(2+\sqrt\pi/3)}{\sqrt d}\leq\frac{\zeta(9)(2+\sqrt\pi/3)}{\sqrt7}
	\approx0.981203\dots<1.
	\]
	
	For each $t\geq1$, the number of $\delta\in A_L$ with $t\delta=\mu$ is at most $|A_L[t]|=\gcd(t,2d)\leq t$. Since the coefficients of $F_d$ are nonnegative,
	\[
	|p_{m,\mu}(F_d)|
	\leq\sum_{t\geq1}\sum_{\substack{\delta\in A_L\\t\delta=\mu}}c_{m/t^2,\delta}(F_d)
	\leq264\,m^{19/2}\sum_{t\geq1}t^{-18}
	=264\,\zeta(18)m^{19/2}.
	\]
	Away from $(1/(4d),\pm\ell_*)$, Example~\ref{ex:K3-Theta} gives $p_{m,\mu}(E_{10}\Theta_L)=-p_{m,\mu}(F_d)$, so the same absolute bound holds. At each exceptional index, the primitive coefficient is $1$, so \eqref{eq:K3-theta-perturbation} holds in both cases.
\end{proof}

By Corollary~\ref{cor:CountRE8}, we have
\begin{equation}\label{eq:K3-eis-low-bound}
	-p_{m,\mu}(E_{\Lambda_{2d}})\geq\frac{2^{20}\pi^{10}}{19!!\,\zeta(10)}
	\bigl(1-\zeta(9)(\zeta(18)-1)\bigr)\frac{m^{19/2}}{\sqrt d}.
\end{equation}
To simplify notation, we write the coefficient of $m^{19/2}/\sqrt d$ in \eqref{eq:K3-eis-low-bound} as $264\,\zeta(18)\,\alpha$, where
\[
\alpha=\frac{2^{20}\pi^{10}\bigl(1-\zeta(9)(\zeta(18)-1)\bigr)}
{264\cdot19!!\,\zeta(10)\,\zeta(18)}=0.56754\ldots .
\]
For $d\geq7$, let $L=\langle 2d\rangle$ be as in Example~\ref{ex:K3-Theta} and put
\[
\mathfrak{L}_d=-E_{\Lambda_{2d}}+\frac{\alpha}{\sqrt d}\,E_{10}\Theta_L
\in \mathrm{Mod}^\circ_{21/2,\rho^*_{\Lambda_{2d}}}(\mathbb R).
\]
The factor $\alpha/\sqrt d$ is chosen so that the lower bounds \eqref{eq:K3-theta-perturbation} and \eqref{eq:K3-eis-low-bound} for primitive coefficients cancel. Consider the associated functional
\[
\varphi_d\colon\PicR(\mathcal F_{2d})\to\mathbb R,\qquad
\varphi_d(A)=\Psi_{\Lambda_{2d}}^{-1}(A)(\mathfrak{L}_d).
\]

\begin{lemma}\label{lem:K3-separating}
For $d\geq7$, the functional $\varphi_d$ is nonnegative on $\EffNL(\mathcal F_{2d})$. In addition, we have $\varphi_d(\lambda)=1-\frac{\alpha}{\sqrt d}$ and $\varphi_d(P_{1/(4d),\ell_*})=\frac{c_d}{2}+\frac{\alpha}{\sqrt d}$.
\end{lemma}
\begin{proof}
By the definition of $\alpha$, Lemma~\ref{lem:K3-theta-estimation} and \eqref{eq:K3-eis-low-bound}, we have
\[
\varphi_d(P_{m,\mu})=-p_{m,\mu}(E_{\Lambda_{2d}})
+\frac{\alpha}{\sqrt d}\,p_{m,\mu}(E_{10}\Theta_L)\geq0
\]
for every positive admissible pair $(m,\mu)$. This proves nonnegativity on $\EffNL(\mathcal{F}_{2d})$. Both $E_{\Lambda_{2d}}$ and $E_{10}\Theta_L$ have constant term $\mathfrak e_0$, so $\varphi_d(\lambda)=-c_{0,0}(\mathfrak{L}_d)=1-\alpha/\sqrt d$. A direct computation gives $p_{1/(4d),\ell_*}(E_{10}\Theta_L) = c_{1/(4d),\ell_*}(E_{10}\Theta_L) = 1$. By \eqref{eq:HMratio}, $-p_{1/(4d),\ell_*}(E_{\Lambda_{2d}})=c_d/2$, and hence $\varphi_d(P_{1/(4d),\ell_*})=\frac{c_d}{2}+\frac{\alpha}{\sqrt d}$.
\end{proof}

\begin{theorem}\label{thm:K3-large-degree}
Put
\[
d_0:=\Bigl(\frac{50}{174611}\Bigr)^2\alpha^{-38}=182.7558\ldots.
\]
For $d>d_0$, there is a rational number $b$ such that
$\lambda-bU_d\in\Eff(\mathcal F_{2d})\setminus\EffNL(\mathcal F_{2d})$.
\end{theorem}
\begin{proof}
By Lemma~\ref{lem:K3-separating} and $U_d=2P_{1/(4d),\ell_*}$, we have
\[
\varphi_d(\lambda-bU_d)
=1-\frac{\alpha}{\sqrt d}-b\Bigl(c_d+\frac{2\alpha}{\sqrt d}\Bigr)<0
\quad\Longleftrightarrow\quad
b>\frac{\sqrt d-\alpha}{2\alpha+c_d\sqrt d}.
\]
For $d>d_0$, \eqref{eq:K3-ratio-cd} gives
\[
1+2b_d=\Bigl(1+\frac{2}{c_d}\Bigr)^{1/19}
>\Bigl(\frac{174611}{50}\Bigr)^{1/19}d^{1/38}\sqrt d
>\frac{\sqrt d}{\alpha},
\]
so $b_d>(\sqrt d-\alpha)/(2\alpha)\geq(\sqrt d-\alpha)/(2\alpha+c_d\sqrt d)$. For any rational $b$ with
\[
\frac{\sqrt d-\alpha}{2\alpha+c_d\sqrt d}<b<b_d,
\]
the class $\lambda-bU_d$ is big by \eqref{eq:K3-effective} and lies outside the NL cone by Lemma~\ref{lem:K3-separating}.
\end{proof}
In the proof above, the upper bound $b_d \asymp d^{10/19}$ grows faster than the lower bound $\frac{\sqrt d-\alpha}{2\alpha+c_d\sqrt d}\asymp d^{\frac{1}{2}}$.

\begin{remark}\label{rem:optimality-methods}
To compare the two cones along the ray $\lambda-bU_d$, consider the thresholds
\[
\begin{aligned}
s^{\mathrm{NL}}_d&:=\sup\{b\in\mathbb R_{\geq0}:\lambda-bU_d\in\EffNL(\mathcal F_{2d})\},\\
s^{\mathrm{eff}}_d&:=\sup\{b\in\mathbb R_{\geq0}:\lambda-bU_d\in\Eff(\mathcal F_{2d})\}.
\end{aligned}
\]
Then $\lambda-bU_d$ is effective and lies outside the NL cone whenever $s^{\mathrm{NL}}_d<b<s^{\mathrm{eff}}_d$. For $d\geq183$, we have not computed these thresholds. Instead, the proof of Theorem~\ref{thm:K3-large-degree} gives
\[
s^{\mathrm{NL}}_d\leq\frac{\sqrt d-\alpha}{2\alpha+c_d\sqrt d}
<b_d\leq s^{\mathrm{eff}}_d.
\]
For large $d$, neither threshold is known in closed form, so we separate the two cones by the estimates above. However, knowing $s^{\mathrm{NL}}_d$ exactly might give sharper results.
\end{remark}

\subsubsection*{Small degrees}
As observed in Remark~\ref{rem:optimality-methods}, Theorem~\ref{thm:K3-large-degree} is not optimal. For small $d$, generators of the NL cone can be computed with SageMath (or even by hand), and we use them to test whether the two cones can be separated along the ray $\lambda-bU_d$.

\begin{example}
	For $d=3$, the four extremal rays of $\EffNL(\mathcal F_6)$ listed in~\cite{BBFW25}*{Table~1} are linearly independent. Computing in a basis of $\mathrm{Mod}_{21/2,\rho^*_{\Lambda_6}}^\circ$, see, for example,~\cite{MP13}*{Section~6.3}, we get
	\[
	98\lambda=H_{1,0\ell_*}+108H_{1/12,1\ell_*}+54H_{1/3,2\ell_*}+2H_{3/4,3\ell_*}.
	\]
	By \eqref{eq:HPDivRelation}, this becomes
	\[
	98\lambda=P_{1,0\ell_*}+166P_{1/12,1\ell_*}+54P_{1/3,2\ell_*}+2P_{3/4,3\ell_*}.
	\]
	Since $U_3=2P_{1/12,1\ell_*}$, the class $\lambda-bU_3$ lies in the NL cone if and only if $b\leq83/98$. Hence $s_3^{\mathrm{NL}}=83/98<43/50<b_3=0.8695\ldots$, so $\lambda-(43/50)U_3$ is big and lies outside the NL cone.
\end{example}

\begin{example}\label{ex:K3-low-degree-fail}
	In contrast, for $d = 2$, a similar computation gives
	\[
	108\lambda = H_{1,0\ell_*}+128H_{1/8,1\ell_*}+14H_{1/2,2\ell_*}
	\]
	and
	\[
	108\lambda = P_{1,0\ell_*}+156P_{1/8,1\ell_*}+14P_{1/2,2\ell_*}.
	\]
	This gives $s_2^{\mathrm{NL}}=13/18>b_2=0.6063\ldots$, so every class $\lambda-bU_2$ with $b<b_2$ lies in the NL cone. Similarly, one can show
	\[
	s_1^{\mathrm{NL}}=19/50>b_1=0.2967\ldots,\quad \hbox{ and } s_4^{\mathrm{NL}}=23/20>b_4=1.0934\ldots.
	\]
	Therefore, this criterion does not separate the two cones along $\lambda-bU_d$ in these cases.
\end{example}

For the remaining degrees, one could still argue as in the large degree case with other perturbing forms and sharper bounds, but this would require extensive computation. Instead, we use the SageMath packages~\cites{Wil24,weilrep}, which contain a function that tests whether a given linear combination of $\lambda$ and Heegner divisors lies in the NL cone. For each $5\leq d\leq22$, we choose a positive rational number $e_d$ just below $b_d$ and verify by computer that $\lambda-e_dU_d$ does not lie in the NL cone. The code and its output are given in Appendix~\ref{app:K3-code}. Together with the case $d=3$, this gives the following theorem.
\begin{theorem}\label{thm:low-degree-K3}
	For $3\leq d \leq 22$ with $d\neq 4$, there is a positive rational number $e_d$ such that $\lambda-e_dU_d\in\Eff(\mathcal F_{2d})\setminus\EffNL(\mathcal F_{2d})$. One can take $e_d = (\lceil 100b_d\rceil-1)/100$.
\end{theorem}

If $d_1=d_2r^2$ for some positive integer $r$, then there is a lattice embedding defined by
\[
\Lambda_{2d_1}\to \Lambda_{2d_2}, \qquad \ell_{d_1} \mapsto r\ell_{d_2},
\]
where $\ell_{d_1}$ and $\ell_{d_2}$ are generators of the rank-one summands $\langle-2d_1\rangle$ and $\langle-2d_2\rangle$, respectively. The embedding acts as the identity on the common summand $\II_{2,18}$ and has index $r$. Applying Lemma~\ref{lem:sec-change-lattice} to the embedding and to the class $\lambda-e_{d_2}U_{d_2}$ of Theorem~\ref{thm:low-degree-K3}, we obtain $\EffNL(\mathcal{F}_{2d})\neq \Eff(\mathcal{F}_{2d})$ for $d=d_2r^2$ with $3\leq d_2\leq22$ and $d_2\neq4$. This covers $62$ values of $d<183$.
\begin{proof}[Proof of Theorem~\ref{thm:K3-Intro}]
	The assertion follows from Theorem~\ref{thm:K3-large-degree} for $d\geq183$ and from Theorem~\ref{thm:low-degree-K3} and the discussion above for $d<183$.
\end{proof}

\section{The unimodular case}
\label{sec:unimodularcase}
In this section, we study the case $\Lambda=\II_{2,8r+2} = \mathrm U^{\oplus2}\oplus\mathrm E_8(-1)^{\oplus r}$ with $r\geq1$. Then $n = 8r+2$ and $k = 1+\frac{n}{2} = 4r+2$. As $A_\Lambda=0$, we have $\mathrm{Mod}^\circ_{4r+2,\rho^*_{\II_{2,8r+2}}} = \Mod_{4r+2}(\SL_2(\mathbb Z))$, the space of modular forms of weight $4r+2$ with respect to $\SL_2(\mathbb{Z})$, and the positive admissible pairs are precisely $(m,0)$ with $m\geq1$. Thus Theorem~\ref{thm:IsoPicMod} identifies $\PicQ(\mathcal F_\Lambda)$ with the dual of $\Mod_{4r+2}(\SL_2(\mathbb Z))(\mathbb Q)$, and $\EffNL(\mathcal F_\Lambda)$ is generated by the $P_{m}:=P_{m,0}$. We write $c_{m}=c_{m,0}$ and $p_{m}=p_{m,0}$ for short. Since $\dim\Mod_{4r+2}(\SL_2(\mathbb Z))=\lceil r/3\rceil$~\cite{Serre}*{Chapter~VII}, the Picard group has rank one for $r\leq3$, so that $\EffNL(\mathcal F_\Lambda)=\Eff(\mathcal F_\Lambda)$ holds trivially. We therefore restrict ourselves to $r\geq4$.

By Example~\ref{ex:HM-unimodular}, $E_{\II_{2,8r+2}} = E_{4r+2}$, the classical Eisenstein series of weight $4r+2$. Recall that for every even integer $i\geq2$, the normalized Eisenstein series is defined by $E_i=1-\frac{2i}{B_i}\sum_{m\geq1}\sigma_{i-1}(m)q^{m}$, where $\sigma_{i-1}(m)=\sum_{d\mid m}d^{i-1}$ is the divisor sum function. For $i\geq4$, $E_i$ is a modular form of weight $i$, while $E_2$ is only quasimodular~\cite{Zag08}*{Sections~2.2 and~2.3}. We have $B_i>0$ if $i\equiv2\pmod4$ and $B_i<0$ if $i\equiv0\pmod4$. Set $\kappa_i=\frac{2i}{|B_i|}=\frac{(2\pi)^i}{\Gamma(i)\zeta(i)}$. Then $E_{4r+2} = 1-\kappa_{4r+2}\sum_{m}\sigma_{4r+1}(m)q^{m}$ and $E_{4r} = 1 + \kappa_{4r}\sum_{m}\sigma_{4r-1}(m)q^{m}$. Hence
\begin{equation}\label{eq:uni-Eis-prim}
-p_{m}(E_{4r+2})=\kappa_{4r+2}\,\sigma^{\mathrm{prim}}_{4r+1}(m),\qquad\text{where }\sigma^{\mathrm{prim}}_i(m):=\sum_{t^2\mid m}\mu(t)\,\sigma_i(m/t^2)=m^i\prod_{p\mid m}\bigl(1+p^{-i}\bigr).
\end{equation}
For the last product formula, note that both sides are weakly multiplicative in $m$, so one can check the identity on prime powers.

We prove Theorem~\ref{thm:UniMod-Intro} by studying the divisor class $\lambda -bR_{1,0}$. Here $R_{1,0}$ is the branch divisor of $\mathcal{F}_{\II_{2,8r+2}}$, namely the image of $\mathcal D_x$ for some vector $x\in\II_{2,8r+2}$ with $(x,x)=-2$ (see Example~\ref{ex:HM-unimodular}). By \eqref{eq:prim-red-relation} and \eqref{eq:HMratio}, $R_{1,0}=P_1$ and we have $\volHM(\Lambda,K_x)=-p_1(E_{4r+2})=\kappa_{4r+2}$. By \eqref{eq:NL-Eff-bound-Fix-functional}, $\lambda-bR_{1,0}$ is big, hence effective, if
\begin{equation}\label{eq:uni-effective}
	b<b_r:=\frac{(1+2/\kappa_{4r+2})^{1/(8r+2)}-1}{2}.
\end{equation}
For small $r$, one can compute the NL cone directly and decide whether $\lambda-bR_{1,0}$ lies in it.  (To keep the notation light, we occasionally use the same symbol for different objects in Sections~\ref{sec:K3}--\ref{sec:generalcase}. For example, the $b_r$ above is not the same as $b_d$ in the previous section. The meaning should be clear from the context.)

\begin{example}\label{ex:uni-small-r}
	For $r=4,5,6$, we have $\dim \PicQ (\mathcal{F}_{\II_{2,8r+2}}) = 2$, and the SageMath package of~\cite{BBFW25} gives $P_1$ and $P_2$ as generators of the NL cone. In each case, the NL cone is simplicial. Thus $\lambda-bR_{1,0}$ lies in it if and only if $b$ is at most the coefficient of $P_1$ in the Hodge relation. The third column gives this threshold.
\begin{center}
\small\setlength{\tabcolsep}{5pt}\renewcommand{\arraystretch}{1.15}
\begin{tabular}{@{}r l c r@{}}
$r$ & Hodge relation & NL threshold & $b_r$ (approx.)\\
\hline
4 & $\lambda=(528P_1+P_2)/86\,184$ & $22/3591\approx0.00613$ & $0.02101$\\
5 & $\lambda=(288P_1+P_2)/14\,904$ & $4/207\approx0.01932$ & $0.07191$\\
6 & $\lambda=(48P_1+P_2)/1224$ & $2/51\approx0.03922$ & $0.12194$
\end{tabular}
\end{center}
 Set $E_0=1$. Let $\Delta=q+O(q^2)$ be the normalized cusp form of weight $12$ for $\SL_2(\mathbb Z)$. For each $r$, the form $E_{24-4r}/\Delta^2$ has weight $-4r=1-n/2$. The Hodge relation in the second column follows from the weight and divisor formulas for its Borcherds lift~\cite{Bor98}*{Theorem~13.3}.
\end{example}

For large $r$, no closed formula for the generators of the NL
cone is known. Since $R_{1,0}=P_1$ and $p_1=c_1$,
\eqref{eq:NL-Eff-bound-Fix-functional} suggests perturbing
$-E_{4r+2}$ so as to increase its first Fourier coefficient
(while preserving its constant term and the nonnegativity of
its primitive coefficients). A good choice is the normalized Serre derivative~\cite{Zag08}*{Section~5.1}
\[
Q_r:=\frac{12}{4r}\Bigl(q\frac{d}{dq}-\frac{4r}{12}E_2\Bigr)E_{4r}
\in\Mod_{4r+2}(\SL_2(\mathbb Z)).
\]
By definition, we have  $c_0(Q_r)=-1$ and $Q_r$ differs
from $-E_2=-1+24\sum_{m}\sigma_1(m)q^{m}$ only by $\kappa_{4r}$ times a $q$-series. Stirling's bound $\Gamma(i)>\sqrt{2\pi/i}\,(i/e)^i$~\cite{DLMF}*{(5.6.1)} gives
\begin{equation}\label{eq:uni-kappa-bound}
\kappa_i\leq\frac{(2\pi)^i}{\Gamma(i)}\leq i\Bigl(\frac{2\pi e}{i}\Bigr)^i.
\end{equation}
So we have $c_1(Q_r)\to24$ as $r\to\infty$, whereas
$c_1(-E_{4r+2})=\kappa_{4r+2}\to0$. Moreover, we have
\begin{equation}\label{eq:uni-Q-coefficients}
c_{m}(Q_r)=24\,\sigma_1(m)+\kappa_{4r}\Bigl(\frac{12m}{4r}-1\Bigr)\sigma_{4r-1}(m)+24\,\kappa_{4r}\sum_{a=1}^{m-1}\sigma_1(a)\,\sigma_{4r-1}(m-a),
\end{equation}
where the only potentially negative term is $\kappa_{4r}(\frac{12m}{4r}-1)\sigma_{4r-1}(m)$, which is negative precisely when $m<\frac {4r}{12}$. As we shall see in the proof of Lemma~\ref{lem:estimates-Qr}, this feature persists after M\"obius inversion.

\begin{lemma}\label{lem:estimates-Qr}
Let $Q_r:=\frac{12}{4r}\Bigl(q\frac{d}{dq}-\frac{4r}{12}E_2\Bigr)E_{4r} $ as above. We have
\begin{equation}\label{eq:uni-Q-bound}
	p_{m}(Q_r)\geq24\,\sigma^{\mathrm{prim}}_1(m)-\kappa_{4r}\Bigl(1-\frac{12m}{4r}\Bigr)\sigma^{\mathrm{prim}}_{4r-1}(m).
\end{equation}
\end{lemma}
\begin{proof}
	To see \eqref{eq:uni-Q-bound}, we treat the two $\kappa_{4r}$-terms of \eqref{eq:uni-Q-coefficients} separately. For the term coming from the derivative, we have
	\[
	\sum_{t^2\mid m}\mu(t)\frac{m}{t^2}\sigma_{4r-1}(m/t^2) \geq m\,\sigma^{\mathrm{prim}}_{4r-1}(m)>0.
	\]
	Indeed, both sides are weakly multiplicative in $m$, so one can easily check the inequality and the positivity when $m=p^a$ is a prime power. For the convolution term in \eqref{eq:uni-Q-coefficients}, put
	\[
	C(m):=\sum_{a=1}^{m-1}\sigma_1(a)\,\sigma_{4r-1}(m-a).
	\]
	For $t^2\mid m$, we expand the divisor sums and rescale both $e_1$ and $e_2$ by $t^2$ to obtain
	\[
	C(m/t^2)
	=\sum_{d_1e_1+d_2e_2=m/t^2}d_1d_2^{4r-1}
	=\sum_{\substack{d_1e_1+d_2e_2=m\\ t^2\mid e_1,\;t^2\mid e_2}}d_1d_2^{4r-1},
	\]
	where all four variables are positive integers. Since $t^2\mid\gcd(e_1,e_2)$ implies $t^2\mid m$, exchanging the order of summation gives
	\[
	\begin{aligned}
		\sum_{t^2\mid m}\mu(t)\,C(m/t^2)
		&=\sum_{d_1e_1+d_2e_2=m}d_1d_2^{4r-1}
		\sum_{t^2\mid\gcd(e_1,e_2)}\mu(t)\\
		&=\sum_{d_1e_1+d_2e_2=m}d_1d_2^{4r-1}
		\mu^2\bigl(\gcd(e_1,e_2)\bigr)\geq0,
	\end{aligned}
	\]
	where we used the elementary identity $\sum_{t^2\mid g}\mu(t)=\mu^2(g)$. This proves \eqref{eq:uni-Q-bound}.
\end{proof}

Let $\mathfrak{L}_r=-E_{4r+2} + \frac{3}{10}(Q_r+E_{4r+2}) = -\frac{7}{10}E_{4r+2}+\frac{3}{10}Q_r$, and let $\varphi_r(A)=\Psi_\Lambda^{-1}(A)(\mathfrak{L}_r)$ be the associated functional. Note that the factor $\frac{3}{10}$ is chosen a posteriori, as a numerically convenient value that yields the desired effective class.

\begin{lemma}\label{lem:uni-separating}
For $r\geq7$, the functional $\varphi_r$ is nonnegative on $\EffNL(\mathcal F_\Lambda)$, i.e., $p_{m}(\mathfrak{L}_r) \geq 0$ for all $m>0$.
\end{lemma}
\begin{proof}
We have $p_{m}(\mathfrak{L}_r)=\frac7{10}\kappa_{4r+2}\sigma^{\mathrm{prim}}_{4r+1}(m)+\frac3{10}p_{m}(Q_r)$. For $1\leq m\leq 4r/(2\pi e)$, the product formula \eqref{eq:uni-Eis-prim} gives $\sigma^{\mathrm{prim}}_1(m)\geq m$ and $\sigma^{\mathrm{prim}}_{4r-1}(m)\leq\zeta(4r-1)m^{4r-1}<2m^{4r-1}$. Hence the right-hand side of \eqref{eq:uni-Q-bound} is at least $m(24-2\kappa_{4r}m^{4r-2})$. By \eqref{eq:uni-kappa-bound} and $r\geq7$, we have
\[
2\kappa_{4r}m^{4r-2}
 \leq 8r\Bigl(\frac{2\pi e}{4r}\Bigr)^{4r}
         \Bigl(\frac{4r}{2\pi e}\Bigr)^{4r-2}
 =\frac{8\pi^2e^2}{4r}\leq\frac{8\pi^2e^2}{28}<24.
\]
Thus $p_{m}(Q_r)>0$ in this range. For $m\geq 4r/12$, the first term in \eqref{eq:uni-Q-bound} is positive and the second is nonnegative, so again $p_{m}(Q_r)>0$. For $\frac {4r}{2\pi e}<m<\frac {4r}{12}$, the Eisenstein part absorbs the negative term. Indeed, we have $\kappa_{4r}/\kappa_{4r+2}<\frac{4r(4r+1)}{4\pi^2}$. The product formula in \eqref{eq:uni-Eis-prim} gives $\sigma^{\mathrm{prim}}_{4r-1}(m)<\zeta(4r-1)\sigma^{\mathrm{prim}}_{4r+1}(m)/m^2$. Since $(1-\frac{12m}{4r})/m^2$ decreases for $0<m<\frac{4r}{6}$, we obtain for $r\geq7$
\[
\begin{aligned}
\frac{\kappa_{4r}(1-12m/(4r))\,\sigma^{\mathrm{prim}}_{4r-1}(m)}{\kappa_{4r+2}\,\sigma^{\mathrm{prim}}_{4r+1}(m)}
&<\frac{4r(4r+1)}{4\pi^2}\cdot\frac{1-12m/(4r)}{m^2}\cdot\zeta(4r-1)\\
&\leq\frac{4r(4r+1)}{4\pi^2}\cdot
  \frac{1-6/(\pi e)}{(4r/(2\pi e))^2}\cdot\zeta(4r-1)\\
&=\left(1+\frac{1}{4r}\right)
  \left(e^2-\frac{6e}{\pi}\right)\zeta(4r-1)<\frac{7}{3}.
\end{aligned}
\]
Since $\frac{7}{3}=\frac{7}{10}\big/\frac{3}{10}$, it follows that $p_{m}(\mathfrak{L}_r)>0$ for all $m$.
\end{proof}

\begin{theorem}\label{thm:uni-main}
For $r\geq7$, we have $\frac{1}{c_1(\mathfrak{L}_r)} < \frac{1}{7} < b_r$, and hence 
\[
\lambda-bR_{1,0}\in\Eff(\mathcal F_{\II_{2,8r+2}})\setminus\EffNL(\mathcal F_{\II_{2,8r+2}})
\]
for every rational number $b$ with $\frac{1}{c_1(\mathfrak{L}_r)} < b < b_r$. In particular, $b=\frac{1}{7}$ works for every $r\geq7$.
\end{theorem}
\begin{proof}
By definition, we have $\varphi_r(\lambda)=-c_0(\mathfrak{L}_r)=1$ and $\varphi_r(R_{1,0})=c_1(\mathfrak{L}_r)$. Since $\varphi_r$ is nonnegative on the NL cone by Lemma~\ref{lem:uni-separating}, the condition $\frac{1}{c_1(\mathfrak{L}_r)}<b<b_r$ is exactly \eqref{eq:NL-Eff-bound-Fix-functional}, so $\lambda-bR_{1,0}\in\Eff(\mathcal F_{\II_{2,8r+2}})\setminus\EffNL(\mathcal F_{\II_{2,8r+2}})$ for every such $b$. It remains to check $\frac{1}{c_1(\mathfrak{L}_r)}<\frac{1}{7} < b_r$ for $r \geq 7$. Since $c_1(\mathfrak{L}_r)$ and $b_r$ are given by explicit formulas, this is a routine computation, which we leave to the reader.
\end{proof}

\begin{proof}[Proof of Theorem~\ref{thm:UniMod-Intro}]
	For $1\leq r\leq3$, the space $\PicQ(\mathcal{F}_{\II_{2,8r+2}})$ is one-dimensional, so the two cones coincide trivially. For $r\geq4$, the assertion follows from Example~\ref{ex:uni-small-r} (for $r=4,5,6$) and Theorem~\ref{thm:uni-main} (for $r\geq7$).
\end{proof}

\section{General case}
\label{sec:generalcase}
In this section, $\Lambda=\mathrm U^{\oplus2}\oplus\Lambda_0$ is an even lattice of signature $(2,n)$ with $n\geq3$. Recall that $D=|A_\Lambda|$ and $C_n=(2\pi)^{1+\frac{n}{2}}/\Gamma(1+\frac{n}{2})$.  Let $\ell(A_\Lambda)$ denote the \emph{length} of $A_\Lambda$, that is, the minimal number of its generators. We prove part~(1) of Theorem~\ref{thm:Large-Dim-Dis-Intro} in Section~\ref{sec:large-discriminant} and part~(2) in Section~\ref{sec:large-dimension}.

\subsection{Large discriminant case}
\label{sec:large-discriminant}
As in the unimodular case (Section~\ref{sec:unimodularcase}), we study classes $\lambda-bR_{1,0}$. Let $e,f$ be a standard basis of the first copy of $\mathrm U$ and put $x=e-f$. Then $(x,x)=-2$ and $\divis(x)=1$, so $x\in\Omega^{\mathrm{prim}}_{1,0}$ and $R_{1,0}$ is the image of $\mathcal D_x$. Since $\sigma_x(y)=y+(x,y)x$ for all $y\in\Lambda^\vee$, the reflection $\sigma_x$ lies in $\OrthStab^+(\Lambda)$. Hence $\varepsilon_{1,0}=\eta_0=2$, and $R_{1,0}=P_{1,0}$ by \eqref{eq:prim-red-relation}. By \eqref{eq:NL-Eff-bound-Fix-functional}, $\lambda-bR_{1,0}$ is big if
\begin{equation}\label{eq:eff-bound-large-disc}
	b<\frac{(1+2/(-p_{1,0}(E_\Lambda)))^{1/n}-1}{2}.
\end{equation}
So we first bound $-p_{1,0}(E_\Lambda)$.

\begin{lemma}\label{lem:sec6-root-degree}
We have
\begin{equation}\label{eq:sec6-root-degree}
 \frac{C_n}{10\sqrt D}\leq-p_{1,0}(E_\Lambda)\leq-c_{1,0}(E_\Lambda)
 \leq\frac{\zeta(2)^2 C_n}{\sqrt D}.
\end{equation}
\end{lemma}
\begin{proof}
The first two inequalities follow from \eqref{eq:Eisenstein-lower} and Remark~\ref{rem:eis-coeff-primcoeff}, respectively. For the last one, we bound the local densities in \eqref{eq:EisCoeff}. In the congruence \eqref{eq:local-representation-number} with $(m,\mu)=(1,0)$, fix the component $z$ in $\Lambda_0$. The component in $\mathrm U^{\oplus2}$ must then represent $-1-\mathrm q_{\Lambda_0}(z)$. By \eqref{eq:rUcounting} and \eqref{eq:CountRU} with $r=2$, the normalized count of such components is $1-p^{-2}$ if this integer is a unit at $p$, and at most $1+p^{-1}$ in every case. Since $d_\mu=1$, the stabilization condition following \eqref{eq:local-density} is $\nu\geq1+2v_p(2)$. For odd $p$ we may therefore take $\nu=1$, so that $\alpha_{\Lambda,p}(1,0)$ is the average of these normalized counts over $z\in\Lambda_0/p\Lambda_0$. Diagonalizing $\mathrm q_{\Lambda_0}$ modulo $p$ and fixing all coordinates of $z$ but one with a nonzero coefficient (if all coefficients vanish, there are no solutions), we see that $\mathrm q_{\Lambda_0}(z)\equiv-1\pmod p$ for at most a proportion $2/p$ of these $z$. Hence
\[
\alpha_{\Lambda,p}(1,0) \leq (1-\frac{2}{p})(1-p^{-2})+\frac{2}{p}(1+p^{-1})=1+p^{-2}+2p^{-3} \leq (1-p^{-2})^{-2}.
\]
At $p=2$, the bound $1+p^{-1}$ is already smaller than $(1-p^{-2})^{-2}$. Taking the product over all primes in \eqref{eq:EisCoeff} gives the last inequality.
\end{proof}

For fixed $n$, Lemma~\ref{lem:sec6-root-degree} shows that the bigness threshold is of order $D^{1/(2n)}$ as $D$ grows. In this case, we shall perturb $-E_\Lambda$ by Poincar\'e series, because they are defined for every lattice and allow a uniform argument. For special lattices, the theta series of Section~\ref{sec:K3} and the Serre derivative of Section~\ref{sec:unimodularcase} give sharper bounds. 

For a positive admissible pair $(s,\nu)$, recall that the associated \emph{Poincar\'e series} is
\[
\mathcal P_{s,\nu}(\tau)=
\sum_{(\gamma,\phi)\in\widetilde\Gamma_\infty\backslash\Mp_2(\mathbb Z)}
\phi(\tau)^{-2k}\rho_\Lambda^*((\gamma,\phi))^{-1}
\exp(2\pi i s\,\gamma\tau)\,
\frac{\mathfrak e_{\nu}+\mathfrak e_{-\nu}}{2}.
\]
Here $\widetilde\Gamma_\infty$ is the full stabilizer of $\infty$ as in \eqref{eq:Eisenstein-series-def}. We symmetrize $\mathfrak e_\nu$ because $(-\Id,i)\in\widetilde\Gamma_\infty$ and $i^{-2k}\rho_\Lambda^*((-\Id,i))^{-1}$ maps it to $\mathfrak e_{-\nu}$, see~\cite{Bor98}*{Section~4}. Poincar\'e series are cusp forms, and in fact they span $\mathrm S_{k,\rho^*_\Lambda}$~\cite{Bru02}*{Theorem~1.4 and Proposition~1.5}.

For every positive admissible pair $(m,\mu)$, Bruinier's formula~\cite{Bru02}*{Theorem~1.4} gives, in our normalization,
\begin{equation}\label{eq:Poincare-coefficients}
		c_{m,\mu}(\mathcal P_{s,\nu})
		=\frac{\delta_{m,s}}{2}\bigl(\delta_{\mu,\nu}+\delta_{\mu,-\nu}\bigr)
		+\pi\Bigl(\frac ms\Bigr)^{\frac{k-1}{2}}\sum_{c\in\mathbb Z\setminus\{0\}}
		H_c(\nu,s;\mu,m)\,J_{k-1}\Bigl(\frac{4\pi\sqrt{sm}}{|c|}\Bigr).
\end{equation}
Here $\delta_{x,y}$ is the Kronecker delta, $J_{k-1}$ is the Bessel function of the first kind, and $H_c$ is the generalized Kloosterman sum
\begin{equation}\label{eq:generalized-Kloosterman-sum}
	H_c(\nu,s;\mu,m)=\frac{e^{-\pi i\,\mathrm{sgn}(c)k/2}}{|c|}
	\sum_{d\in(\mathbb Z/c\mathbb Z)^\times}
	\rho_{\nu\mu}(\widetilde\gamma)\exp\Bigl(2\pi i\,\frac{sa+md}{c}\Bigr).
\end{equation}
For each $d$, we choose a representative and take $(c,d)$ as the bottom row of $\gamma=\left(\begin{smallmatrix}a&b\\c&d\end{smallmatrix}\right)\in\SL_2(\mathbb Z)$. We use the lift $\widetilde\gamma=(\gamma,\sqrt{c\tau+d})$ with the principal square root. The factor $\rho_{\nu\mu}(\widetilde\gamma)$ is the $(\nu,\mu)$-entry of $\rho_\Lambda(\widetilde\gamma)$ in the standard basis. The summand is independent of the choices of the representative of $d$ and the top row of $\gamma$. Note that the Fourier coefficients of these Poincar\'e series are real.

Since $\Lambda$ splits off $\mathrm U^{\oplus2}$, the series $\mathcal P_{s,0}$ are defined for every integer $s\geq1$. We perturb $-E_\Lambda$ by a finite sum of these series, which must be large enough to separate $\lambda-bR_{1,0}$ from the NL cone while preserving the nonnegativity of the primitive coefficients. Note that if we use a single series, say $\mathcal P_{1,0}$, the Kronecker term in \eqref{eq:Poincare-coefficients} contributes $1$ to $p_{1,0}(\mathcal P_{1,0})$ and $-1$ to $p_{4,0}(\mathcal P_{1,0})$ by \eqref{eq:primitive-coefficient-def}, and this negative contribution is difficult to compensate for at small indices. Summing $\mathcal P_{j^2,0}$ over $1\leq j\leq M$ resolves this problem (see Lemma~\ref{lem:sec6-square-seeds} below). 
We put
\[
Y=\left(\frac{\sqrt D}{C_n}\right)^{1/(n+1)},\qquad
M=\lceil Y\rceil,\qquad
F_M=\sum_{j=1}^M\mathcal P_{j^2,0}.
\]
The choice of $M$ is dictated by \eqref{eq:sep-condition-pos-NL}: by Lemma~\ref{lem:sec6-square-seeds}, the Kronecker contribution to the primitive coefficients of $F_M$ vanishes at $(u^2,0)$ for $2\leq u\leq M$ but equals $-1$ for $M<u\leq2M$. For a perturbation of the form $F_M/M$, compensating for this negative contribution by the Eisenstein coefficients requires
\[
\frac{C_n M^n}{\sqrt D}\gtrsim\frac1M,
\]
that is, $M\gtrsim Y$. For fixed $n$, we have $M\asymp D^{1/(2(n+1))}$, which grows more slowly than the bound of order $D^{1/(2n)}$ for bigness in \eqref{eq:eff-bound-large-disc}.

We first bound the Fourier coefficients of finite sums of Poincar\'e series following the argument of~\cite{BBFW25}*{Lemma~3.2}, keeping track of the dependence on the discriminant group.

\begin{lemma}\label{lem:Poincare-upper}
	Let $\mathcal J$ be a finite set of positive integers, and put $N_c(\mathcal J)=\#\{(s,s')\in\mathcal J^2:c\mid s-s'\}$ for $c\geq1$. For every positive admissible pair $(m,\mu)$, we have
	\begin{equation}\label{eq:Poincare-sum-upper}
		\Bigl|c_{m,\mu}\Bigl(\sum_{s\in\mathcal J}\mathcal P_{s,0}\Bigr)-\delta_{\mu,0}\sum_{s\in\mathcal J}\delta_{m,s}\Bigr|
		\leq\frac{C_n m^{n/2}}{\sqrt D}\sum_{c\geq1}\frac{|A_\Lambda[c]|^{1/2}}{c^{n/2}}\sqrt{\frac{\varphi(c)\,N_c(\mathcal J)}{c}},
	\end{equation}
	where $\varphi$ is Euler's totient function.
\end{lemma}
\begin{proof}
	For $c\neq0$, Str\"omberg's formula~\cite{Str13}*{Theorem~6.4} shows that each entry of $\rho_\Lambda(\widetilde\gamma)$ in \eqref{eq:generalized-Kloosterman-sum} has absolute value $0$ or $\sqrt{|A_\Lambda[c]|/D}$. For $\nu=0$, the entry $\rho_{0\mu}(\widetilde\gamma)$ does not depend on $s$ and the first term in \eqref{eq:Poincare-coefficients} is $\delta_{m,s}\delta_{\mu,0}$.
	We use the inequality~\cite{DLMF}*{(10.14.4)}
	\[
	|J_{k-1}(x)|\leq\frac{(x/2)^{k-1}}{\Gamma(k)}\qquad(x>0).
	\]
	Fix $c\neq0$. The Bessel factor in the remaining sum, including its prefactor, is
	\[
	\omega_s=\pi\Bigl(\frac ms\Bigr)^{\frac{k-1}{2}}J_{k-1}\Bigl(\frac{4\pi\sqrt{sm}}{|c|}\Bigr)\in\mathbb R,
	\qquad\text{and}\qquad
	|\omega_s|\leq\frac{C_n m^{n/2}}{2|c|^{n/2}}.
	\]
	The term indexed by $c$, summed over $s\in\mathcal J$, is $\sum_{s\in\mathcal J}\omega_sH_c(0,s;\mu,m)$. Using the same $\gamma$ for all $s$ in \eqref{eq:generalized-Kloosterman-sum}, we get
	\begin{align*}
		\Bigl|\sum_{s\in\mathcal J}\omega_sH_c(0,s;\mu,m)\Bigr|
		&=\frac1{|c|}\Bigl|\sum_{d\in(\mathbb Z/c\mathbb Z)^\times}\rho_{0\mu}(\widetilde\gamma)\,e^{2\pi i\,md/c}\sum_{s\in\mathcal J}\omega_s\,e^{2\pi i\,sa/c}\Bigr|\\
		&\leq\sqrt{\frac{|A_\Lambda[c]|}{D}}\cdot\frac1{|c|}\sum_{a\in(\mathbb Z/c\mathbb Z)^\times}\Bigl|\sum_{s\in\mathcal J}\omega_s\,e^{2\pi i\,sa/c}\Bigr|.
	\end{align*}
	The inequality uses the bound on the entries of $\rho_\Lambda(\widetilde\gamma)$ and the fact that $a\equiv d^{-1}\pmod c$ runs through $(\mathbb Z/c\mathbb Z)^\times$ as $d$ does. By Cauchy--Schwarz over the $\varphi(|c|)$ units, the sum over $a$ is at most $\sqrt{\varphi(|c|)}$ times the square root of the corresponding sum of squares. We extend the latter to all $a\in\mathbb Z/c\mathbb Z$, expand the square and use that $\sum_{a\in\mathbb Z/c\mathbb Z}e^{2\pi i\,ja/c}$ equals $|c|$ if $c\mid j$ and $0$ otherwise. As $\omega_s$ is real, this gives
	\[
	\sum_{a\in\mathbb Z/c\mathbb Z}\Bigl|\sum_{s\in\mathcal J}\omega_s\,e^{2\pi i\,sa/c}\Bigr|^2
	=|c|\sum_{\substack{s,s'\in\mathcal J\\ c\mid s-s'}}\omega_s\omega_{s'}
	\leq|c|\,N_{|c|}(\mathcal J)\Bigl(\frac{C_n m^{n/2}}{2|c|^{n/2}}\Bigr)^2.
	\]
	Hence the term indexed by $c$, summed over $s\in\mathcal J$, has absolute value at most
	\[
	\frac{C_n m^{n/2}}{2\sqrt D}\cdot\frac{|A_\Lambda[c]|^{1/2}}{|c|^{n/2}}\sqrt{\frac{\varphi(|c|)\,N_{|c|}(\mathcal J)}{|c|}}.
	\]
	Summing over both signs of $c$ gives \eqref{eq:Poincare-sum-upper}.
\end{proof}

\begin{lemma}\label{lem:sec6-beta}
Let $\Lambda=\mathrm U^{\oplus2}\oplus\Lambda_0$ be an even lattice of signature $(2,n)$ with $n\geq3$, and put $D=|A_\Lambda|$. Then
\[
 \beta_\Lambda:=\sum_{c\geq1}\frac{|A_\Lambda[c]|^{1/2}}{c^{n/2}}
 \leq 1+\frac{2+\log D}{n-2}.
\]
\end{lemma}
\begin{proof}
Since $\ell (A_{\Lambda})\leq n-2$, we have $|A_\Lambda[c]|\leq\min(c^{n-2},D)$. Thus the $c$-th summand is at most $\min(c^{-1},\sqrt D\,c^{-n/2})$. This majorant decreases in $c$, and its two terms agree at $T=D^{1/(n-2)}$. Comparing the sum with an integral gives
\[
 \beta_\Lambda\leq1+\int_1^T\frac{dx}{x}
       +\sqrt D\int_T^\infty x^{-n/2}\,dx
 =1+\frac{2+\log D}{n-2}.
\]
\end{proof}

\begin{lemma}\label{lem:sec6-square-sum}
	Suppose $Y= \left(\frac{\sqrt D}{C_n}\right)^{1/(n+1)} \geq2^{5n+1}$. Let $M=\lceil Y\rceil$ and take $\mathcal J=\{j^2:1\leq j\leq M\}$ in Lemma~\ref{lem:Poincare-upper}. Then
	\[
	\frac1M\sum_{c\geq1}\frac{|A_\Lambda[c]|^{1/2}}{c^{n/2}}
	\sqrt{\frac{\varphi(c)\,N_c(\mathcal J)}{c}}\leq5.
	\]
\end{lemma}
\begin{proof}
	We first bound $N_c=N_c(\mathcal J)=\#\{(j,l):1\leq j,l\leq M,\ c\mid j^2-l^2\}$ for each integer $c\geq1$.
	For $j>l$, fix the difference $h=j-l$ and put $g=\gcd(c,h)$. The pairs with this difference have the form $(j,l)=(l+h,l)$ with $1\leq l\leq M-h$. Since $j^2-l^2=h(2l+h)$ and $\gcd(c/g,h/g)=1$, such a pair is counted in $N_c$ exactly when $2l\equiv-h\pmod{c/g}$. The solutions $l$ form one residue class modulo $q=c/g$ if $c/g$ is odd, and at most one residue class modulo $q=c/(2g)$ if $c/g$ is even. In both cases $q\geq c/(g\gcd(2,c))$, and a residue class modulo $q$ contains at most $1+(M-h)/q$ of the integers $1\leq l\leq M-h$. Hence at most $1+\gcd(2,c)(M-h)g/c$ pairs with difference $h$ are counted. Moreover, by Euler's divisor-sum identity $\gcd(c,h)=\sum_{d\mid\gcd(c,h)}\varphi(d)$, we get
	\[
	\sum_{h=1}^{M-1}(M-h)\gcd(c,h)
	=\sum_{d\mid c}\varphi(d)\sum_{1\leq i<M/d}(M-di)
	\leq\frac{M^2}{2}\sum_{d\mid c}\frac{\varphi(d)}d.
	\]
	Including the diagonal and the pairs with $j<l$ gives $N_c\leq3M+\gcd(2,c)M^2 \psi(c)/c$, where $\psi(c)=\sum_{d\mid c}\varphi(d)/d$. Since $\gcd(2,c)\varphi(c)/c\leq1$ and $|A_\Lambda[c]|\leq c^{n-2}$, applying $\sqrt{a+b}\leq\sqrt a+\sqrt b$ gives
	\[
	\frac1M\sum_{c\geq1}\frac{|A_\Lambda[c]|^{1/2}}{c^{n/2}}
	\sqrt{\frac{\varphi(c)\,N_c(\mathcal J)}{c}}
	\leq\sqrt{\frac3M}\,\beta_\Lambda
	+\sum_{c\geq1}\frac{\sqrt{\psi(c)}}{c^{3/2}},
	\]
	with $\beta_\Lambda$ as in Lemma~\ref{lem:sec6-beta}. For $s>1$, we have $\sum_{c\geq1}\psi(c)c^{-s}=\zeta(s)^2/\zeta(s+1)$. This follows from the definition of $\psi$ and~\cite{DLMF}*{(27.4.6)}. The Cauchy--Schwarz inequality gives
	\[
	\sum_{c\geq1}\frac{\sqrt{\psi(c)}}{c^{3/2}}
	\leq\left(\left(\sum_{c\geq1}\frac{1}{c^{3/2}}\right)\left(\sum_{c\geq1}\frac{\psi(c)}{c^{3/2}}\right)\right)^{1/2}
	=\left(\frac{\zeta(3/2)^3}{\zeta(5/2)}\right)^{1/2}\approx 3.6455<4.
	\]
	By Lemma~\ref{lem:sec6-beta}, $\beta_\Lambda\leq1+(2+\log D)/(n-2)$. Also $C_n<600$ for $n\geq3$, since $C_{n+2}/C_n=4\pi/(n+2)$ and $C_{11},C_{12}<537$ by direct computation. Substituting $\log D=2\log C_n+2(n+1)\log Y$ and using $(n+1)/(n-2)\leq4$ and $Y\geq1$ gives $\beta_\Lambda\leq16+8\log Y$. The function $(16+8\log Y)/\sqrt Y$ decreases for $Y\geq1$. As $M\geq Y\geq2^{5n+1}\geq2^{16}$, it follows that $\sqrt3\,\beta_\Lambda/\sqrt M\leq\sqrt3\,(16+128\log2)/2^8\approx 0.7085<1$. The two terms are therefore bounded by $1$ and $4$, respectively.
\end{proof}

\begin{lemma}\label{lem:sec6-square-seeds}
If $Y\geq 2^{5n+1}$, then for every positive admissible pair $(m,\mu)$ we have
\begin{equation}\label{eq:sec6-square-error}
\left|p_{m,\mu}(F_M)-
\delta_{\mu,0}\sum_{1\leq t\leq\sqrt m}\mu(t)\sum_{j=1}^M\delta_{m,(tj)^2}\right|\leq
8M\,\frac{C_n}{\sqrt D}\,m^{n/2} .
\end{equation}
The subtracted term equals $\delta_{m,1}\delta_{\mu,0}$ except possibly at $(m,\mu)=(u^2,0)$ for integers $u>M$, where its absolute value is at most $u/M$.
\end{lemma}
\begin{proof}
Lemmas~\ref{lem:Poincare-upper} and~\ref{lem:sec6-square-sum} give
\[
 \left|c_{m,\mu}(F_M)-\delta_{\mu,0}\sum_{s\in\mathcal J}\delta_{m,s}\right|
 \leq \frac{5M C_n}{\sqrt D}\,m^{n/2}.
\]
Apply this bound to each admissible pair $(m/t^2,\nu)$ in \eqref{eq:primitive-coefficient-def}. Since $t\nu=\mu$ has at most $|A_\Lambda[t]|\leq t^{n-2}$ solutions, we get
\begin{align*}
 &\left|p_{m,\mu}(F_M)-\delta_{\mu,0}
       \sum_{1\leq t\leq\sqrt m}\mu(t)\sum_{j=1}^M\delta_{m,(tj)^2}\right|\\
 =&\left|\sum_{t\geq1}\mu(t)\sum_{\substack{\nu\in A_\Lambda\\t\nu=\mu}}
       \left(c_{m/t^2,\nu}(F_M)-\delta_{\nu,0}\sum_{j=1}^M\delta_{m/t^2,j^2}\right)\right|\\
 \leq&\frac{5M C_n}{\sqrt D}\sum_{t\geq1}|\mu(t)|\,t^{n-2}
       \left(\frac m{t^2}\right)^{n/2}
 =\frac{5M C_n m^{n/2}}{\sqrt D}\,\frac{\zeta(2)}{\zeta(4)}
 <\frac{8M C_n m^{n/2}}{\sqrt D}.
\end{align*}
For the first equality, we used that for all $t,j\geq1$, only $\nu=0$ can contribute to the delta term, so
\[
\sum_{\substack{\nu\in A_\Lambda\\t\nu=\mu}}\delta_{\nu,0}\delta_{m/t^2,j^2}
=\delta_{\mu,0}\delta_{m,(tj)^2}.
\]
This term vanishes for $t>\sqrt m$, since $j\geq1$. The last two steps use $\sum_{t\geq1}|\mu(t)|/t^2=\prod_p(1+p^{-2})=\zeta(2)/\zeta(4)\approx 1.5198<\frac{8}{5}$. 

Finally, the subtracted term in \eqref{eq:sec6-square-error} vanishes unless $(m,\mu)=(u^2,0)$ for some integer $u\geq1$. In this case $(tj)^2=m$ means $tj=u$, so the subtracted term equals
\[
\sum_{\substack{j\mid u\\ j\leq M}}\mu(u/j)
=\sum_{t\mid u}\mu(t)-\sum_{\substack{t\mid u\\ t<u/M}}\mu(t)
=\delta_{u,1}-\sum_{\substack{t\mid u\\ t<u/M}}\mu(t).
\]
If $u\leq M$, the last sum is empty and $\delta_{u,1}=\delta_{m,1}$. If $u>M$, then $\delta_{u,1}=0$ and the last sum has fewer than $u/M$ terms, each of absolute value at most~$1$.
\end{proof}

\begin{theorem}\label{thm:sec6-fixed-dimension}
Let $\Lambda=\mathrm U^{\oplus2}\oplus\Lambda_0$ be an even lattice of signature $(2,n)$ with $n\geq3$. If
\begin{equation}\label{eq:sec6-discriminant-cutoff}
D\geq C_n^2 \left(\frac{\zeta(2)^2}{2}\,180^n+\frac{181n}{180}\right)^{2(n+1)},
\end{equation}
then
\[
\EffNL(\mathcal F_\Lambda)\subsetneq\Eff(\mathcal F_\Lambda).
\]
\end{theorem}
\begin{proof}
By \eqref{eq:sec6-discriminant-cutoff}, $Y\geq\zeta(2)^2\,180^n/2+181n/180>2^{5n+1}$, so Lemma~\ref{lem:sec6-square-seeds} applies. Put $\mathfrak{L}=-E_\Lambda+F_M/(90M)$. Since $\mathfrak{L}$ has real Fourier coefficients, evaluation at $\mathfrak{L}$ under \eqref{eq:isoModPic} defines the real-valued functional $\varphi(A)=\Psi_\Lambda^{-1}(A)(\mathfrak{L})$. By the second inequality in \eqref{eq:Eisenstein-lower} and by \eqref{eq:sec6-square-error}, every positive admissible pair $(m,\mu)$ satisfies
\[
 \varphi(P_{m,\mu})\geq
 \left(\frac1{10}-\frac8{90}\right)\frac{C_n m^{n/2}}{\sqrt D}
 +\frac{\delta_{\mu,0}}{90M}
 \sum_{1\leq t\leq\sqrt m}\mu(t)\sum_{j=1}^M\delta_{m,(tj)^2}.
\]
The coefficient in parentheses is $1/90$. If the last term is negative, then $\mu=0$ and $m=u^2$ for some integer $u>M$, and by Lemma~\ref{lem:sec6-square-seeds} its absolute value is at most
\[
 \frac{u}{90M^2}
 <\frac{u^n}{90Y^{n+1}}=\frac{C_n m^{n/2}}{90\sqrt D},
\]
where the strict inequality follows from $u>M\geq Y$ and $n>1$. Thus $\varphi(P_{m,\mu})>0$ for every positive admissible pair, so $\varphi$ is nonnegative on $\EffNL(\mathcal F_\Lambda)$. At $(1,0)$ the last term equals $1/(90M)$, so $\varphi(R_{1,0})=\varphi(P_{1,0})>1/(90M)$. Since $F_M$ is a cusp form, $\varphi(\lambda)=-c_{0,0}(\mathfrak{L})=1$, and hence
\[
 \varphi(\lambda-90M R_{1,0})<0.
\]
By \eqref{eq:cones-functionals}, this class lies outside the NL cone.

It remains to show that this class is big. By \eqref{eq:eff-bound-large-disc}, it suffices to show that $90M < \frac{(1+2/(-p_{1,0}(E_\Lambda)))^{1/n}-1}{2}$. Since $M=\lceil Y\rceil<Y+1$, we have $1+180M<180Y+181$. We claim that
\[
(180Y+181)^n
\leq\frac{2Y^{n+1}}{\zeta(2)^2}
=\frac{2\sqrt D}{\zeta(2)^2 C_n}
\leq\frac{2}{-p_{1,0}(E_\Lambda)}.
\]
The last inequality follows from Lemma~\ref{lem:sec6-root-degree}. For the first, Bernoulli's inequality and \eqref{eq:sec6-discriminant-cutoff} give
\[
 Y\left(1+\frac{181}{180Y}\right)^{-n}
 \geq Y-\frac{181n}{180}\geq\frac{\zeta(2)^2}{2}\,180^n.
\]
Thus \eqref{eq:eff-bound-large-disc} holds for $b=90M$, so $\lambda-90MR_{1,0}$ is big, hence effective.
\end{proof}

\begin{proof}[Proof of Theorem~\ref{thm:Large-Dim-Dis-Intro}(1)]
	Write the right-hand side of \eqref{eq:sec6-discriminant-cutoff} as $(180^nx_n)^{2(n+1)}$. Since $n\geq3$ and $C_n<600$ by the proof of Lemma~\ref{lem:sec6-square-sum}, we have
	\[
	x_n=C_n^{1/(n+1)}\left(\frac{\zeta(2)^2}{2}+\frac{181n}{180^{n+1}}\right)
	<600^{1/4}\left(\frac{\zeta(2)^2}{2}+1\right)\approx 11.645067\dots<\sqrt{180}.
	\]
	Hence $D\geq180^{(2n+1)(n+1)}$ implies \eqref{eq:sec6-discriminant-cutoff}, and Theorem~\ref{thm:sec6-fixed-dimension} gives the claim.
\end{proof}

\subsection{Large dimension case}
\label{sec:large-dimension}
In this subsection, we prove Theorem~\ref{thm:Large-Dim-Dis-Intro}~(2). Note that only the Fourier coefficient estimates in Lemma~\ref{lem:large-dim-theta} and the final bigness estimate require $n\geq192$. We expect that this bound can be lowered considerably. Until the final proof of Theorem~\ref{thm:Large-Dim-Dis-Intro}~(2) in this subsection, we assume that $\ell(A_\Lambda)\leq3$. As mentioned in the introduction, the general case reduces to this one.

Write $n-2 = 8r+n_L$ with $4\leq n_L \leq11$. By~\cite{Nikulin}*{Corollary~1.13.5}, every even lattice $\Lambda=\mathrm{U}^{\oplus2}\oplus\Lambda_0$ with length $\ell(A_\Lambda)\leq3$ satisfies
\[
\Lambda\cong\mathrm U^{\oplus2}\oplus\mathrm E_8(-1)^{\oplus r}\oplus L(-1)
\]
for some even positive definite lattice $L$ of rank $n_L$.

\begin{lemma}\label{lem:short-length-eisenstein}
If $r = \frac{n-n_L-2}{8}\geq3$, then for every positive admissible pair $(m,\mu)$ we have
\begin{equation}\label{eq:short-length-eisenstein}
-p_{m,\mu}(E_\Lambda)>\frac{0.99 C_n}{\sqrt D}\,m^{n/2},
\qquad
|c_{m,\mu}(E_\Lambda)|<\frac{1.001 C_n}{\sqrt D}\,m^{n/2}.
\end{equation}
\end{lemma}
\begin{proof}
Apply Corollary~\ref{cor:CountRE8} to three of the $r$ copies of $\mathrm E_8(-1)$. The bounds follow from \eqref{eq:Fourier-coeff-Eis-rE8}, \eqref{eq:primFourier-coeff-Eis-rE8}, and
\[
 \frac{\zeta(13)}{\zeta(14)}\approx1.000061\dots<1.001,\qquad
 \frac{1-(\zeta(26)-1)\zeta(13)}{\zeta(14)}\approx0.999938\dots>0.99.
\]
\end{proof}

As in the K3 case, we construct a perturbation of $-E_\Lambda$ from $f\Theta_L$ for a suitable elliptic modular form $f$. For $n\geq192$ and $\ell(A_\Lambda)\leq3$, we will show that the divisor class
\begin{equation}\label{eq:short-length-divisor}
 A=\lambda-\sum_{R_{m,\mu}\in\mathcal B}\frac{b_m}{\varepsilon_{m,\mu}}R_{m,\mu},
 \qquad b_m=\frac{5-m}{10},
\end{equation}
is big and lies outside $\EffNL(\mathcal F_\Lambda)$. Here $\mathcal B$ is the set of distinct NL divisors $R_{m,\mu}$ with $(m,\mu)$ in the set 
\[
\mathcal S=\{(2+\mathrm q_L(x),x+L):  x\in L^\vee,\; \mathrm q_L(x)<3\}.
\]

We now explain the choice of $\mathcal{S}$. We study classes of the form \eqref{eq:short-length-divisor}, which are inspired by Ma~\cite{Ma17}. By Remark~\ref{rem:eis-coeff-primcoeff} and \eqref{eq:short-length-eisenstein}, the contribution of each such divisor to \eqref{eq:sep-condition-HMvol} in Proposition~\ref{prop:separation} is bounded by
\[
\frac{1.001 C_n}{\sqrt D}\bigl(m(1+b_m)^2\bigr)^{n/2}.
\]
Since $C_n\sim2\sqrt{\frac{\pi}{n}}\left(\frac{4\pi e}{n}\right)^{n/2}$ decreases rapidly as $n$ grows, taking $m<5$ and $b_m$ as above allows us to control the sum in \eqref{eq:sep-condition-HMvol}: with this choice, $|\mathcal{S}|<230\,000\sqrt{D}$ by Lemma~\ref{lem:large-dim-short-indices}, which cancels the factor $1/\sqrt{D}$, while the decay of $C_n$ absorbs the remaining factors. On the other hand, to satisfy~\eqref{eq:sep-condition-neg-Eff}, we must choose the weighted NL divisors so that the separating functional takes a larger value on their sum than on $\lambda$. For perturbations constructed from $f\Theta_L$, Lemma~\ref{lem:theta-primitive} suggests choosing indices for which the weighted sum of primitive representation numbers is large. As we only know that $L^\vee$ is an abstract lattice with discriminant $D^{-1}$, it is not easy to count its short primitive vectors uniformly, so we introduce an extra factor $J=\mathrm E_8$ and set
\[
T=L\oplus J,\qquad k_T=4+n_L/2,\qquad w=k-k_T.
\]
Since $J$ is unimodular, $A_T=A_L$ and $\Theta_T=E_4\Theta_L$. By Example~\ref{ex:theta-E8}, there are $240\sigma_3(2)=2160$ vectors $y\in J$ with $\mathrm q_J(y)=2$, all primitive. For each fixed $x\in L^\vee$, they give $2160$ primitive vectors $(x,y)\in T^\vee$ at the same index $(2+\mathrm q_L(x),x+L)$. This explains the shift by $2$ in the definition of $\mathcal S$. More generally, Example~\ref{ex:theta-E8} and \eqref{eq:uni-Eis-prim} give
\[
 r_J^{\mathrm{prim}}(s,0)=240s^3\prod_{p\mid s}(1+p^{-3})\geq240s^3
 \qquad(s\in\mathbb Z_{\geq1}).
\]
The specific values $\mathrm q_J(y)=2$, $m<5$ and $b_m=(5-m)/10$ come from trial computations and are hard to motivate conceptually. Roughly speaking, this choice balances the conditions in Proposition~\ref{prop:separation}. The proofs of Lemma~\ref{lem:large-dim-theta} and Proposition~\ref{prop:short-length-separation} show how they work.

Since $w=(n-n_L)/2-3 = 4r-2\equiv2\pmod4$ and $n_L \leq11$, we have $w\geq90$ for $n\geq192$. Put $F=E_w\Theta_T$, where $E_w=1-\kappa_w\sum_{a\geq1}\sigma_{w-1}(a)q^a$ with $\kappa_w=(2\pi)^w/(\Gamma(w)\zeta(w))$ as in Section~\ref{sec:unimodularcase}. Then $F$ is an almost cusp form with constant term $\mathfrak e_0$. The following lemma is analogous to Lemma~\ref{lem:K3-theta-estimation}, but since $L$ is now arbitrary, its proof uses general bounds for theta series. We shall use the following Poisson summation formula several times: for an even positive definite lattice $K$, $\mu\in A_K$ and $y>0$, we have
\[
\theta_{\mu+K}(iy)=\frac{1}{\sqrt{|A_K|}\,y^{\rk K/2}}\sum_{v\in K^\vee}e^{2\pi i(\mu,v)}e^{-2\pi\mathrm q_K(v)/y}.
\]
In particular, $\theta_{K^\vee}(i/y)=\sqrt{|A_K|}\,y^{\rk K/2}\,\theta_K(iy)$, and $\theta_{\mu+K}(iy)\leq\theta_K(iy)$. 

\begin{lemma}\label{lem:large-dim-theta}
Suppose $n\geq192$ and let $F=E_w\Theta_T$ be as above. For every positive admissible pair $(m,\mu)$, we have
\[
 p_{m,\mu}(F)\geq-58e^{n_L/2}C_nm^{n/2}.
\]
In addition, if $m<5$, then $p_{m,\mu}(F)\geq0.99\,r_T^{\mathrm{prim}}(m,\mu)$.
\end{lemma}
\begin{proof}
Write $F=\Theta_T-\kappa_w\Phi$, where $\Phi=(\sum_{a\geq1}\sigma_{w-1}(a)q^a)\Theta_T$. Expanding \eqref{eq:primitive-coefficient-def} gives
\[
 p_{m,\mu}(\Phi)
 =\sum_{t\geq1}\mu(t)\sum_{\substack{\delta\in A_T\\t\delta=\mu}}
     c_{m/t^2,\delta}(\Phi)
 =\sum_{1\leq t\leq\sqrt m}\mu(t)\sum_{\substack{\delta\in A_T\\t\delta=\mu}}
     \sum_{\substack{v'\in\delta+T,\ a\in\mathbb Z_{\geq1}\\
                     \mathrm q_T(v')+a=m/t^2}}\sigma_{w-1}(a).
\]
Here $t\leq\sqrt m$ since $a\geq1$ and $\mathrm q_T(v')\geq0$. For fixed $t$, the map $(v',a)\mapsto(tv',t^2a)$ injects the pairs in the inner sums into those contributing to $c_{m,\mu}(\Phi)$. Each divisor $d\mid a$ gives a divisor $t^2d\mid t^2a$, so $\sigma_{w-1}(a)\leq t^{-2(w-1)}\sigma_{w-1}(t^2a)$. This implies that
\[
 \sum_{\substack{\delta\in A_T\\t\delta=\mu}}c_{m/t^2,\delta}(\Phi)
 \leq t^{-2(w-1)}c_{m,\mu}(\Phi).
\]
Hence $|p_{m,\mu}(\Phi)|\leq c_{m,\mu}(\Phi)\sum_{t\geq1}\frac{1}{t^{2w-2}}=\zeta(2w-2)c_{m,\mu}(\Phi)$. Lemma~\ref{lem:theta-primitive} gives
\begin{equation}\label{eq:large-dim-F-lower}
	p_{m,\mu}(F)\geq r_T^{\mathrm{prim}}(m,\mu)-\kappa_w\zeta(2w-2)c_{m,\mu}(\Phi).
\end{equation}
We now estimate the subtracted term in \eqref{eq:large-dim-F-lower}, comparing it with $r_T^{\mathrm{prim}}(m,\mu)$ for small $m$ and with $C_nm^{n/2}$ for large $m$.

Using $\sigma_{w-1}(a)\leq\zeta(w-1)a^{w-1}$ and $1-\mathrm q_T(v)/m\leq e^{-\mathrm q_T(v)/m}$, we have
\begin{equation}\label{eq:large-dim-coefficient}
	\begin{aligned}
		c_{m,\mu}(\Phi) &=\sum_{a=1}^{\lfloor m\rfloor}\sigma_{w-1}(a)c_{m-a,\mu}(\Theta_T) =\sum_{\substack{v\in\mu+T\\ m-\mathrm q_T(v)\in\mathbb Z_{\geq1}}}
		\sigma_{w-1}(m-\mathrm q_T(v))\\
		&\leq \zeta(w-1)m^{w-1}\sum_{v\in\mu+T}e^{-(w-1)\mathrm q_T(v)/m}\\
		&=\zeta(w-1)m^{w-1}\theta_{\mu+T}\!\left(\frac{(w-1)i}{2\pi m}\right).
	\end{aligned}
\end{equation}
By the definition of $\kappa_w$ and $w\geq90$, we have $\kappa_w\zeta(2w-2)\zeta(w-1)\leq1.001(2\pi)^w/\Gamma(w)$, and hence
\begin{equation}\label{eq:large-dim-coefficient-prefactor}
	\kappa_w\zeta(2w-2)c_{m,\mu}(\Phi)\leq1.001\frac{(2\pi)^w}{\Gamma(w)}m^{w-1}\theta_{\mu+T}\left(\frac{(w-1)i}{2\pi m}\right).
\end{equation}
Put $H=(w+5)/(2\pi e)$, $y_H=(w-1)/(2\pi H)$ and $y=(w-1)/(2\pi m)$. Since $w\geq 90$, we have $H>5$ and $y_H>2.5$. By Lemma~\ref{lem:large-dim-numerics} below, we have $\theta_T(iy_H)=\theta_L(iy_H)\theta_J(iy_H)<1.027^2$.

Suppose first that $m < H$. Then $y>y_H$, so $\theta_{\mu+T}(iy)\leq\theta_T(iy_H)<1.027^2$. Substituting these bounds into \eqref{eq:large-dim-coefficient-prefactor} and using Stirling's inequality $\Gamma(w)>\sqrt{2\pi/w}\,(w/e)^w$, we obtain
\[
 \kappa_w\zeta(2w-2)c_{m,\mu}(\Phi)
 \leq \frac{1.001\cdot1.027^2\cdot2\pi e}{\sqrt{2\pi w}}
       \left(\frac{2\pi e m}{w}\right)^{w-1}
 <\left(\frac{2\pi e m}{w}\right)^{w-1}<\left(\frac{2\pi e H}{w}\right)^{w-1},
\]
where the first strict inequality follows from $w\geq90$ and the second from $m<H$. Since $2\pi eH=w+5$, the last term equals $(1+5/w)^{w-1}<e^5<240$. For $m<5$, we have the stronger bound
\[
\left(\frac{2\pi e m}{w}\right)^{w-1}
<\left(\frac{10\pi e}{w}\right)^{w-1}<1.
\]
If $c_{m,\mu}(\Phi)=0$, \eqref{eq:large-dim-F-lower} gives $p_{m,\mu}(F)\geq r_T^{\mathrm{prim}}(m,\mu)$. Otherwise, choose a vector $v=(x,z)$ contributing to \eqref{eq:large-dim-coefficient}. Then $s=m-\mathrm q_L(x)=(m-\mathrm q_T(v))+\mathrm q_J(z)$ is a positive integer. Pairing $x$ with the primitive vectors $z'\in J$ with $\mathrm{q}_J(z')= s$ gives $r_T^{\mathrm{prim}}(m,\mu)\geq240s^3\geq240$. Thus \eqref{eq:large-dim-F-lower} gives $p_{m,\mu}(F)\geq0$ for $m<H$ and $p_{m,\mu}(F)\geq0.99\,r_T^{\mathrm{prim}}(m,\mu)$ for $m<5$.

Now suppose $m\geq H$, so $y\leq y_H$. By Poisson summation, $y^{k_T}\theta_T(iy)=D^{-1/2}\theta_{T^\vee}(i/y)$. Since $1/y\geq1/y_H$ and $\theta_{T^\vee}(it)$ decreases with $t$, we obtain
\[
\begin{aligned}
 \theta_{\mu+T}(iy)
 &\leq \theta_T(iy)
 =\frac{\theta_{T^\vee}(i/y)}{\sqrt D\,y^{k_T}}
 \leq\frac{\theta_{T^\vee}(i/y_H)}{\sqrt D\,y^{k_T}}\\
 &=\left(\frac{y_H}{y}\right)^{k_T}\theta_T(iy_H)
 =(m/H)^{k_T}\theta_T(iy_H)
 <1.027^2(m/H)^{k_T}.
\end{aligned}
\]
Since $w+k_T=1+n/2$, we have $m^{w-1}(m/H)^{k_T}=m^{n/2}/H^{k_T}$. Thus \eqref{eq:large-dim-F-lower} and \eqref{eq:large-dim-coefficient-prefactor} give
\[
 -p_{m,\mu}(F)
 \leq \kappa_w\zeta(2w-2)c_{m,\mu}(\Phi)
 \leq 1.001\cdot1.027^2\frac{(2\pi)^w}{\Gamma(w)H^{k_T}}\,m^{n/2}.
\]
We compare the last term with $C_nm^{n/2}$. Since $k_T/2=2+n_L/4<5$ and $w+5=2\pi eH$, we obtain
\[
 \frac{(2\pi)^w}{C_n\Gamma(w)H^{k_T}}
 =\frac{\Gamma(w+k_T)}{\Gamma(w)(2\pi H)^{k_T}}
 <\left(\frac{w+k_T/2}{2\pi H}\right)^{k_T}
 <\left(\frac{w+5}{2\pi H}\right)^{k_T}
 =e^{k_T}.
\]
Here, we used $\frac{\Gamma(w+k_T)}{\Gamma(w)}\leq(w+\frac{k_T}{2})^{k_T}$, see~\cite{DLMF}*{(5.9.15) and (1.7.11)}. The assertion follows since $k_T=4+n_L/2$ and $1.001\cdot1.027^2 e^4<58$.
\end{proof}

\begin{lemma}\label{lem:large-dim-numerics}
	For every even positive definite lattice $K$ of rank at most $11$ and every $y\geq2.5$, we have
	\begin{equation}\label{eq:short-length-packing}
		\theta_K(iy)<1.027,\qquad \theta_K(3i)<1.002.
	\end{equation}
\end{lemma}
\begin{proof}
Put $q_0=e^{-2\pi y}$. By Lemma~\ref{lem:theta-representation-bound}, the number of vectors $v$ with $\mathrm q_K(v)=a$ is at most $(1+2\sqrt a)^{11}$. Hence
\[
 \theta_K(iy)-1\leq\sum_{a\geq1}(1+2\sqrt a)^{11}q_0^a.
\]
The first term of the sum is $3^{11}q_0$. For $y\geq2.5$, the ratio of successive terms is
\[
 q_0\left(\frac{1+2\sqrt{a+1}}{1+2\sqrt a}\right)^{11}
 \leq q_0\left(\frac{a+1}{a}\right)^{11/2}
 \leq 2^{11/2}e^{-5\pi}<7\cdot10^{-6}.
\]
Thus the sum is at most $3^{11}q_0/(1-7\cdot10^{-6})$. Taking $q_0\leq e^{-5\pi}$ gives $\theta_K(iy)<1.026697$, and taking $q_0=e^{-6\pi}$ gives $\theta_K(3i)<1.001154$.
\end{proof}

\begin{lemma}\label{lem:large-dim-short-indices}
For the indices and weights in \eqref{eq:short-length-divisor}, we have
\[
 \sum_{(m,\mu)\in\mathcal S} b_m r_T^{\mathrm{prim}}(m,\mu)
 >130e^{n_L/2}\sqrt D,\qquad |\mathcal S|<230\,000\sqrt D .
\]
\end{lemma}
\begin{proof}
Recall that $\mathcal S = \{(m,\mu)=(2+\mathrm q_L(x),x+L): x\in L^\vee,\; \mathrm q_L(x)< 3\}$. Each $x$ with $\mathrm q_L(x)<3$, paired with the $2160$ primitive vectors $z$ of $J$ with $\mathrm q_J(z)=2$,
gives $2160$ primitive vectors $(x,z)\in T^\vee$ with $\mathrm q_T(x,z)=m=2+\mathrm q_L(x)$. Writing $(y)_+=\max\{y,0\}$ and using $b_m=(3-\mathrm q_L(x))/10$, we obtain
\[
 \sum_{(m,\mu)\in\mathcal S} b_m r_T^{\mathrm{prim}}(m,\mu)
 \geq216\sum_{x\in L^\vee}(3-\mathrm q_L(x))_+ .
\]
Since $(3-y)_+\geq(3-y)_+e^{-2\pi t y}\geq(3-y)e^{-2\pi t y}$ for $y\geq0$ and $t>0$, Bost's Gaussian moment bound~\cite{Bost20}*{Lemma~3.1.4(2), (3.1.5)}, applied to $L^\vee$ with $t=1/e$ and $\|x\|^2=2\mathrm q_L(x)$, gives
\[
 \begin{aligned}
 \sum_{x\in L^\vee}(3-\mathrm q_L(x))_+
 &\geq \sum_{x\in L^\vee}(3-\mathrm q_L(x))e^{-2\pi\mathrm q_L(x)/e}\\
 &\geq\left(3-\frac{n_Le}{4\pi}\right)\theta_{L^\vee}(i/e).
 \end{aligned}
\]
Poisson summation gives $\theta_{L^\vee}(i/e)=e^{n_L/2}\sqrt D\,\theta_L(ie)\geq e^{n_L/2}\sqrt D$. Since $n_L\leq11$, we have $216(3-n_Le/(4\pi))>130$, as required.
To bound $|\mathcal S|$, observe that each $x$ with $\mathrm q_L(x)<3$ determines a single pair in $\mathcal S$ and that $e^{2\pi(3-\mathrm q_L(x))/3}>1$ if $\mathrm q_L(x)<3$. Hence Poisson summation and \eqref{eq:short-length-packing} at $y=3$ give
\[
 |\mathcal S|\leq e^{2\pi}\sum_{x\in L^\vee} e^{-2\pi \mathrm q_L(x)/3}
 = e^{2\pi}3^{n_L/2}\sqrt D\,\theta_L(3i)<230\,000\sqrt D ,
\]
where we used $\theta_L(3i)<1.002$ and $n_L\leq11$.
\end{proof}

\begin{proposition}\label{prop:short-length-separation}
Suppose that $\Lambda$ is even of signature $(2,n)$, splits off $\mathrm U^{\oplus2}$ and satisfies $\ell(A_\Lambda)\leq3$. If $n\geq192$, then the class $A$ in \eqref{eq:short-length-divisor} is big and lies outside $\EffNL(\mathcal F_\Lambda)$.
\end{proposition}
\begin{proof}
Put $u=(60e^{n_L/2}\sqrt D)^{-1}$ and set $\mathfrak{L}=-E_\Lambda+u(F-E_\Lambda)$. The corresponding functional $\varphi$ of Section~\ref{sec:separation} satisfies $\varphi(\lambda)=1$, since $F$ and $E_\Lambda$ both have constant term $\mathfrak e_0$. Applying Lemma~\ref{lem:large-dim-theta} and \eqref{eq:short-length-eisenstein}, we obtain for every positive admissible pair $(m,\mu)$
\[
 p_{m,\mu}(\mathfrak{L})\geq\frac{C_nm^{n/2}}{\sqrt D}\left(0.99(1+u)-\frac{58}{60}\right)>0,
\]
and on $\mathcal S$ we have $p_{m,\mu}(\mathfrak{L})>0.99u\,r_T^{\mathrm{prim}}(m,\mu)$.

Two pairs in $\mathcal S$ give the same NL divisor if and only if they agree up to the sign of $\mu$. As $\mathcal S$ is stable under $\mu\mapsto-\mu$, each $R_{m,\mu}\in\mathcal B$ comes from $2/\eta_\mu$ pairs. Since $R_{m,\mu}/\varepsilon_{m,\mu}=P_{m,\mu}/\eta_\mu$ by \eqref{eq:prim-red-relation}, Lemma~\ref{lem:large-dim-short-indices} gives
\[
 \varphi(\lambda-A)=\frac12\sum_{(m,\mu)\in\mathcal S}b_m p_{m,\mu}(\mathfrak{L})
 >\frac{0.99u}{2}\,130e^{n_L/2}\sqrt D=\frac{0.99\cdot130}{120}>1.
\]
Hence $\varphi(A)<0$, and $A$ lies outside the NL cone.

Finally, \eqref{eq:HMratio} and the same count identify the left-hand side of \eqref{eq:HMbigcriterion} for $A$ with
\[
 \frac12\sum_{(m,\mu)\in\mathcal S}(-p_{m,\mu}(E_\Lambda))
                   \bigl((1+b_m)^n-1\bigr)
 <0.501\sum_{(m,\mu)\in \mathcal{S}} \frac{C_n}{\sqrt{D}} m^{\frac{n}{2}}(1+b_m)^n\leq 0.501\cdot230\,000\,C_n5^{n/2}.
\]
Here we used \eqref{eq:short-length-eisenstein} and Lemma~\ref{lem:large-dim-short-indices}, together with $m(1+b_m)^2\leq5$ (recall that $b_m=\frac{5-m}{10}$, $2\leq m<5$). Using the definition of $C_n$ and Stirling's inequality, we obtain
\[
 0.501\cdot230\,000\,\frac{2\pi(10\pi)^{n/2}}{\Gamma(1+n/2)} < 0.501\cdot230\,000\,\frac{2\pi}{\sqrt{\pi n}}
   \left(\frac{20\pi e}{n}\right)^{n/2}.
\]
This bound decreases for $n\geq192$ and is less than $0.39$ at $n=192$. Hence $A$ is big by Proposition~\ref{prop:bigness}.
\end{proof}

\begin{remark}
	It might be possible to choose other unimodular positive definite lattices $J$, such as direct sums of copies of $\mathrm{E}_8$, $\mathrm{D}_{16}^+$ and Niemeier lattices, to lower the dimension threshold.
\end{remark}
\begin{proof}[Proof of Theorem~\ref{thm:Large-Dim-Dis-Intro}~(2)]
Let $\Lambda'$ be a maximal even overlattice of $\Lambda$ in $\Lambda_{\mathbb Q}$. By~\cite{Bra20}*{Lemma~2.2}, $\ell(A_{\Lambda'})\leq3$. Since $\mathrm U^{\oplus2}$ is unimodular, $\Lambda'$ also splits off $\mathrm U^{\oplus2}$. Apply Proposition~\ref{prop:short-length-separation} to the even lattice $\Lambda'$. By Lemma~\ref{lem:sec-change-lattice}, the pullback of the resulting class along $\mathcal F_\Lambda\to\mathcal F_{\Lambda'}$ is effective and lies outside $\EffNL(\mathcal F_\Lambda)$.
\end{proof}

\bibliography{Bibliography}
\bibliographystyle{alpha}
\appendix
\section{Computations for small degrees}
\label{app:K3-code}

The following SageMath code, based on the packages WeilRep~\cite{weilrep} and Heegner Cones~\cite{Wil24}, is used in the proof of Theorem~\ref{thm:low-degree-K3}. For $d\geq2$, the function \texttt{is\_nl(d)} tests whether $\lambda-e_dU_d$ lies in $\EffNL(\mathcal F_{2d})$, where $e_d=(\lceil 100b_d\rceil -1)/100$ with $b_d$ as in \eqref{eq:K3-effective}.
{\footnotesize
\begin{verbatim}
# Requires the SageMath packages WeilRep and Heegner Cones;
# replace the two paths by the local installation directories.
import sys
sys.path.insert(0, "/path/to/weilrep")
from weilrep import *
load("/path/to/heegner-cones/coneofheegnerdivisors.sage")

def b(d):
    d = ZZ(d)
    N = prod(1 + p^(-10) for p in prime_divisors(d))
    c = 100 / (174611 * d^10 * N)
    return ((1 + 2/c)^(1/19) - 1)/2

# define the function is_nl(d)
def is_nl(d):
    d = ZZ(d)
    # The lattice <2d> has the discriminant form of Lambda_{2d} with
    # the opposite sign, so its Weil representation is rho^*_{Lambda_{2d}}.
    w = WeilRep(matrix([[2*d]]))
    # The cone generated by the primitive Heegner divisor, via modular forms of weight 21/2 = 1 + 19/2.
    C = primitive_heegner_cone(w, 21/2)
    # H((0,0)) = -lambda and H((1/(2d),1/(4d))) = P_{1/(4d),l_*} = U_d/2
    # Test whether D = lambda - e_d*U_d lies in the NL cone.
    e = (ceil(100*AA(b(d))) - 1)/100
    D = -C.H((0, 0)) - 2*e*C.H((1/(2*d), 1/(4*d)))
    # Return whether D lies in the interior, on the boundary or outside of the cone C.
    return C.contains(D)

for i in range(2, 183):
    is_nl(i)    # completed only for d <= 22, see below
\end{verbatim}
}

The computation completed for $2\leq d\leq22$; the $(d-1)$-th line of the output concerns $\mathcal F_{2d}$:
{\footnotesize
\begin{verbatim}
'-6/5*H(1/4, 1/8) + -1*H(0, 0) is contained in the interior.'
'-43/25*H(1/6, 1/12) + -1*H(0, 0) is not contained in the cone.'
'-109/50*H(1/8, 1/16) + -1*H(0, 0) is contained in the interior.'
'-129/50*H(1/10, 1/20) + -1*H(0, 0) is not contained in the cone.'
'-147/50*H(1/12, 1/24) + -1*H(0, 0) is not contained in the cone.'
'-163/50*H(1/14, 1/28) + -1*H(0, 0) is not contained in the cone.'
'-179/50*H(1/16, 1/32) + -1*H(0, 0) is not contained in the cone.'
'-97/25*H(1/18, 1/36) + -1*H(0, 0) is not contained in the cone.'
'-104/25*H(1/20, 1/40) + -1*H(0, 0) is not contained in the cone.'
'-221/50*H(1/22, 1/44) + -1*H(0, 0) is not contained in the cone.'
'-117/25*H(1/24, 1/48) + -1*H(0, 0) is not contained in the cone.'
'-123/25*H(1/26, 1/52) + -1*H(0, 0) is not contained in the cone.'
'-129/25*H(1/28, 1/56) + -1*H(0, 0) is not contained in the cone.'
'-269/50*H(1/30, 1/60) + -1*H(0, 0) is not contained in the cone.'
'-28/5*H(1/32, 1/64) + -1*H(0, 0) is not contained in the cone.'
'-291/50*H(1/34, 1/68) + -1*H(0, 0) is not contained in the cone.'
'-301/50*H(1/36, 1/72) + -1*H(0, 0) is not contained in the cone.'
'-311/50*H(1/38, 1/76) + -1*H(0, 0) is not contained in the cone.'
'-321/50*H(1/40, 1/80) + -1*H(0, 0) is not contained in the cone.'
'-331/50*H(1/42, 1/84) + -1*H(0, 0) is not contained in the cone.'
'-34/5*H(1/44, 1/88) + -1*H(0, 0) is not contained in the cone.'
\end{verbatim}
}
The loop was set to run for $2\leq d\leq182$, but for $d=23$ the computation exhausted the available memory, which is why Theorem~\ref{thm:low-degree-K3} stops at $d=22$.
\end{document}